\documentclass[11pt, oneside]{article}
\usepackage{amsmath, amsthm, amssymb, graphicx, esint, geometry, mathtools, listings, xcolor,array,booktabs,tabu,mathrsfs,setspace,caption,quiver}
\usepackage{titlesec}
\usepackage[bookmarks=true, colorlinks, citecolor=blue, linkcolor=blue]{hyperref}
\titleformat{\section}{\centering\Large\bfseries}{\thesection}{1em}{}

\usepackage{etoolbox}
\let\easyOriginalFigure\figure
\RenewDocumentCommand{\figure}{o}{%
    \IfNoValueTF{#1}{\easyOriginalFigure}{%
        \ifstrequal{#1}{h!}{\easyOriginalFigure[!ht]}{\easyOriginalFigure[#1]}%
    }%
}

\theoremstyle{plain}
\newtheorem{theorem}{Theorem}
\newtheorem{lemma}{Lemma}[section]

\newtheorem{proposition}{Proposition}[section]
\newtheorem{question}{Question}

\theoremstyle{remark}
\newtheorem*{remark}{Remark}
\theoremstyle{definition}
\newtheorem{definition}{Definition}[section]

\newcommand{\R}{\mathbb{R}}
\newcommand{\C}{\mathbb{C}}

\newcommand{\Z}{\mathbb{Z}}
\newcommand{\N}{\mathbb{N}}

\renewcommand{\d}{\mathrm{d}}
\newcommand{\e}{\mathrm{e}}

\newcommand{\II}{\mathrm{I\mkern-1.5mu I}}
\newcommand{\interior}{\mathrm{int\,}}
\newcommand{\Hess}{\mathrm{Hess\,}}
\newcommand{\Area}{\mathrm{Area}}
\newcommand{\ep}{\varepsilon}

\newcommand{\diag}[1]{\operatorname{diag}\left\{#1\right\}}
\usetikzlibrary{arrows.meta,calc,decorations.pathreplacing}
\usepackage{enumitem}
\usepackage[backend=biber,style=alphabetic,maxalphanames=3,minalphanames=1,sorting=nyt,giveninits=true,isbn=false,url=false]{biblatex}
\title{\vspace{-1.5em}{Positive Ricci curvature for prescribed two-torus actions on simply connected four-manifolds}}
\author{\vspace{+2em}{Jiaming Hu}}
\date{}

\newcommand{\Ric}{\mathrm{Ric}}
\hypersetup{hypertexnames=false}
\begin{document}
\graphicspath{{.}}
\DeclareGraphicsExtensions{.pdf, .jpg, .tif, .png}

\maketitle
\vspace{-4em}

\thispagestyle{empty}

\begin{abstract}
    Let $M$ be a closed simply connected smooth four-manifold equipped with an effective smooth $T^2$-action. We prove that $M$ admits a Riemannian metric of positive Ricci curvature invariant under the given action. Our proof is constructive.
\end{abstract}

\section{Introduction}

The study of curvature on Riemannian manifolds with symmetries has a long history in differential geometry. Orlik and Raymond gave an equivariant classification of simply connected closed four-manifolds admitting a smooth effective $T^2$-action \cite[\S\S~4--5]{OrlikRaymond1970}. According to their result, such manifolds are all diffeomorphic to connected sums of $S^4$, $\mathbb{CP}^2$, $\overline{\mathbb{CP}}^2$ and $S^2\times S^2$. Sha and Yang \cite{ShaYang1993} later showed that all the above manifolds admit metrics of positive Ricci curvature. Therefore, a natural question is the following:

\begin{question}
    For any simply connected closed four-manifold $M$ admitting a smooth and effective $T^2$-action, does there exist a metric of positive Ricci curvature on $M$ which is invariant under some $T^2$ action (might not the original action)?
\label{A}
\end{question}

Wiemeler \cite[Cor.~2.6]{Wiemeler2016} tells us that such manifolds admit $T^2$-invariant positive scalar curvature metrics. Reiser \cite[Thm.~B and \S~4.1]{Reiser2024}, in turn, constructed torus-invariant metrics of positive Ricci curvature on connected sums of an arbitrary finite number of copies of $S^2\times S^2$. Recently, Ozuch, Li--Sun, Broder--Lafuente and Chu--Stern, each by a different method, constructed $T^2$-invariant positive Einstein metrics on connected sums of an arbitrary finite number of copies of $S^2\times S^2$ \cite{Ozuch2026,LiSun2026,BroderLafuente2026,ChuStern2026}. In particular, Li and Sun \cite[Thm.~1.2]{LiSun2026} gave a necessary and sufficient topological condition (namely, the improved Hitchin--Thorpe inequality) for such a manifold to admit a positive toric Einstein metric, thereby completely answering the Einstein version of Question~\ref{A}. However, if a $T^2$-action is prescribed in advance on a manifold satisfying the improved Hitchin--Thorpe inequality, then there does not necessarily exist a positive Einstein metric invariant under this \textbf{prescribed} $T^2$-action. For example, the Hirzebruch surface $\mathbb{F}_2$ is diffeomorphic to $S^2\times S^2$, which admits the standard product Einstein metric. However, as observed by Li and Sun \cite[Remark~7.12]{LiSun2026}, the standard toric action on $\mathbb{F}_2$ admits no invariant Einstein metric. This raises the question of whether a similar obstruction persists when the Einstein condition is relaxed to positive Ricci curvature. In other words, we pose the following question, which is stronger than Question~\ref{A}:

\begin{question}
    Given a smooth and effective $T^2$-action on a simply connected closed four-manifold $M$, can we construct a metric of positive Ricci curvature on $M$ with respect to which this \textbf{prescribed} $T^2$-action acts by isometries?
\end{question}

This paper gives an affirmative answer to this question:

\begin{theorem}
    Every smooth effective $T^2$-action on a closed, simply connected
    four-manifold preserves a Riemannian metric of positive Ricci curvature.
\end{theorem}

The idea of our proof is as follows. We find a suitable circle subgroup $K$ of $T^2$ such that $M/K\cong S^3$, and denote the corresponding quotient map by $\pi_K: M\to M/K$. We denote the fixed points of the $T^2$-action on $M$ by $\{x_1,\cdots,x_m\}$, take sufficiently small, mutually disjoint neighborhoods $D_i$ of the $x_i$ (each homeomorphic to $D^4$), and write $D=\bigcup D_i$. We shall construct a suitable metric $h$ on $(M\setminus\interior D)/K$, pull it back via $\pi_K$, and then combine it with a metric in the orbit direction to obtain a metric on $M\setminus\interior D$. On the small balls $D_i$, we construct a $T^2$-invariant metric of positive Ricci curvature and require it to satisfy appropriate boundary conditions; we can then use Perelman's gluing theorem \cite[\S~4]{Perelman1997} to glue these into a global metric on $M$, and finally we verify that this metric is $T^2$-invariant. After introducing the basic topological preliminaries and the meaning of the notation in the next section, we will describe our proof strategy in more detail.

\begin{remark}
    Bazaikin and Matvienko \cite[\S~3, pp.~779--780]{BazaikinMatvienko2007}
    previously claimed an affirmative answer to this question.
    However, a gap in their proof was subsequently pointed out by
    Corro and Galaz-Garc{\'i}a \cite{CorroGalazGarcia2019}.
    In fact, we observe that the Gauss--Bonnet theorem rules out the existence of the geodesic quadrilateral $\Pi$ required in their construction of the metric on $M/T^2$. In this paper we adopt an independent proof of the theorem.
\end{remark}

Before we formally begin, let us first fix our notational conventions. Let $(M,g)$ be a Riemannian manifold, and let $\nabla$ be the Levi--Civita connection of $g$. For $X,Y\in\Gamma(TM)$ and $f\in C^{\infty}(M)$, the Hessian and the Laplacian of $f$ are defined, respectively, by
\[
    \Hess f(X,Y)\coloneqq X(Yf)-(\nabla_XY)f,\qquad\Delta f\coloneqq\operatorname{tr}_g\Hess f.
\]

Let $\Sigma\subset M$ be a smooth hypersurface with a chosen unit normal vector field $\nu$. For $X,Y\in\Gamma(T\Sigma)$, our convention in this paper for the second fundamental form is
\[
    \II(X,Y)\coloneqq g(\nabla_X\nu,Y).
\]
When $\Sigma=\partial\Omega$ is the smooth boundary of a domain $\Omega$, unless otherwise stated, $\nu$ is always taken to be the outward unit normal vector with respect to $\Omega$.

Let $G$ be a compact Lie group acting smoothly on $M$. For $x\in M$, we call $G_x\coloneqq\{g\in G\,|\, gx=x\}$ its isotropy group, which is a closed subgroup of $G$; the $G$-orbit of $x$ is defined as $G(x)\coloneqq\{gx\,|\, g\in G\}\subset M$. The classical orbit--stabilizer theorem (see classical textbooks on group actions, e.g., \cite[Cor.~VI.1.3]{Bredon1972}) tells us that we have the following canonical diffeomorphism:
\[
    \begin{aligned}
        G/G_x &\overset{\cong}{\longrightarrow} G(x)\\
        gG_x &\longmapsto g(x).
    \end{aligned}
\]

\textbf{Acknowledgements}: The author thanks his advisor, Professor Jian Ge, for suggesting this problem and for helpful discussions with the author. The author also thanks his classmates Zhuoxuan Wu, Can Huang and Yifan Jin for their help during the completion of this paper.

\textbf{AI declaration}: In the writing of this paper, ChatGPT 6 Astra provided the author with a great deal of help. It first provided a weaker version of the theorem and, in its proof, proposed the approach of constructing the target metric via $M/K$, which became the proof framework of this paper. Subsequently, the author collaborated with the AI to obtain a proof of the full theorem. The author bears full responsibility for the correctness and readability of the paper.

\section{Topological preliminaries}

According to the classical results of Orlik--Raymond \cite[\S\S~4.1--4.3, 5.1--5.2]{OrlikRaymond1970}, if $M$ is a simply connected closed four-manifold admitting a (smooth and effective) $T^2$-action, and this action has $m$ fixed points, then $B\coloneqq M/T^2$ is an $m$-gon. We denote the vertices of this polygon by $p_1,\cdots,p_m$, and denote by $\gamma_i$ the edge bounded by $p_{i-1}$ and $p_i$ (indices are taken modulo $m$). The vertex $p_i$ of the polygon corresponds to a fixed point in $M$, denoted by $x_i$, and the preimages in $M$ of the interior points of the edge $\gamma_i$ have isotropy group $H_i\coloneqq S^1_{v_i}$, where
\[
    S_v^1 \coloneqq \{[tv] : t \in \mathbb{R}/(2\pi\mathbb{Z})\}\cong S^1 \subset T^2,
\]
and we call $v_i=(m_i,n_i)\in \Z^2$ the \textbf{weight} of the edge $\gamma_i$, where $\gcd(m_i,n_i)=1$. Finally, the interior points of the polygon correspond to the part of $M$ on which the action is free, i.e., their isotropy groups in $M$ are trivial. The work of Orlik--Raymond tells us that the diffeomorphism type of $M$ is completely determined by the number of edges of the polygon and their weights, and that the weights of adjacent edges satisfy $|\det(v_i,v_{i+1})|=1$. From now on we will use $p:M\to B$ to denote the orbit map of this $T^2$-action.

\begin{definition}
    Let $w,u,v\in\Z^2$. We say that a vector $w=(m,n)\in\Z^2$ is primitive if $\gcd(m,n)=1$. We say that $\{u,v\}$ is a basis of $\Z^2$ if $|\det(u,v)|=1$.
\end{definition}

Clearly, when $\{u,v\}$ is a basis of $\Z^2$, every element of $\Z^2$ can be written uniquely in the form $au+bv$, where $a,b\in\Z$.

\begin{lemma}
    Let $u,v\in\Z^2$ be two primitive vectors satisfying $\det(u,v)\neq0$. Then $S_u^1S_v^1=T^2$, where the left-hand side of the equality denotes the product of groups $S_u^1S_v^1=\{\phi_1\phi_2\,|\,\phi_1\in S_u^1,\phi_2\in S^1_v\}$, and $S_u^1\cap S_v^1$ is a finite cyclic group of order $|\det(u,v)|$.
    \label{cap}
\end{lemma}
\begin{proof}
    Since $u$ is a primitive vector, there exists $u'\in \Z^2$ such that $\det(u,u')=1$. We then write the coordinates of $v$ in the basis $\{u,u'\}$ as $v=au+bu'$; applying $\det(u,\cdot)$ to both sides and using the linearity of the determinant, we obtain $\det(u,v)=b\neq0$ by assumption. Moreover, in this basis $S^1_u,S^1_v$ can be expressed as
    \[
        \begin{gathered}
            S^1_u=\{(\e^{\sqrt{-1}t},1)\,|\,t\in\R\};\\
            S^1_v=\{(\e^{\sqrt{-1}as},\e^{\sqrt{-1}bs})\,|\,s\in\R\}.
        \end{gathered}
    \]
    Then clearly $S_u^1S_v^1=T^2$, and $[sv]\in S^1_u\cap S^1_v$ implies $\e^{\sqrt{-1}bs}=1$; up to congruence, this equation has $|b|$ solutions $s=\frac{2l\pi}{|b|}$, where $l=0,\cdots,|b|-1$. Therefore $S^1_u\cap S^1_v\cong \Z_{|b|}=\Z_{|\det(u,v)|}$.
\end{proof}

\begin{lemma}
    There exists a primitive vector $w\in \Z^2$ such that $\det(w,v_i)\neq 0,\,\forall i\in\{1,\cdots,m\}$, and if we set $K=S^1_w\subset T^2$, then $M/K\cong S^3$.
\end{lemma}

\begin{proof}
    Let $w=(1,N)$, where $N=1+\max |n_i|$; it is easy to verify that $w$ satisfies the condition. We now turn to the second half of the lemma.

    Using the orbit--stabilizer theorem, together with the results of \cite{OrlikRaymond1970} and Lemma \ref{cap}, we obtain the following table:

    \begin{table}[htbp]
        \centering
        \renewcommand{\arraystretch}{1.8}
        \resizebox{0.8\textwidth}{!}{
            \begin{tabular}{c c c c c c}
                \toprule
                & $T^2_x$ & $T^2(x)$ & $T^2(x)/K$ & $K_x:=K\cap T^2_x$ & $K(x)=K/K_x$ \\
                \midrule
                $p(x)\in\text{vertex}$ & $T^2$ & \text{pt} & \text{pt} & $K$ & \text{pt} \\
                $p(x)\in\interior{\gamma_i}$ & $H_i$ & $T^2/H_i$ & \text{pt} & $S^1_w\cap S^1_{v_i}\cong\mathbb Z_{k_i}$ & $S^1_w/\mathbb Z_{k_i}\cong S^1$ \\
                $p(x)\in\interior B$ & $\{e\}$ & $T^2$ & $T^2/K\cong S^1$ & $\{e\}$ & $K=S^1_w$ \\
                \bottomrule
            \end{tabular}
        }
    \end{table}

    Here $k_i\coloneqq|\det(w,v_i)|\in\N^{*}$.
    \cite[\S\S~1.12, 4.2]{OrlikRaymond1970} tells us that $M\cong (B\times T^2)/\sim$, where $\sim$ means collapsing along the corresponding $H_i$ over each edge $\gamma_i$, and collapsing the whole $T^2$ over the vertices. Since the polygon $B\cong D^2$, combining this with the table above and Lemma \ref{cap}, we obtain $M/K\cong (D^2\times S^1)/\sim$, where $\sim$ means quotienting out the $S^1$ over $\partial D^2$; and $S^3\cong(D^2\times S^1)/\sim$ is evident.
\end{proof}

In what follows we write $S^3=\{(Z_1,Z_2)\,|\,|Z_1|^2+|Z_2|^2=1\}$, and identify $C\coloneqq\{|Z_1|=1\}$ with $\partial B$. Thus we may naturally regard $p_1,\cdots,p_m$ as points of $C\subset S^3$, and regard $\gamma_1,\cdots,\gamma_m$ as segments of $C$. If we parametrize $S^3$ in the polar-coordinate form $(Z_1,Z_2)=(\cos\rho \e^{\sqrt{-1}s},\sin\rho \e^{\sqrt{-1}\psi})$, then $\rho\in[0,\pi/2]$ can be understood as the distance from the axis $C$, $s\in[0,2\pi)$ can be understood as the arc-length parameter of $C$, and $\psi\in[0,2\pi)$ represents the angle of rotation around the axis $C$ (one may also understand this as saying that $(s,\rho)$ gives Fermi coordinates on $B$, while $\psi$ corresponds to the parameter of $T^2/K\cong S^1$).

Next we wish to find good coordinate systems on $M$. Using the classical results of \cite{Bredon1972} and \cite{OrlikRaymond1970}, we can set up the following coordinate systems with good properties near the fixed points and near the points of $p^{-1}(\interior\gamma_i)$:

\begin{lemma}
    For a fixed point $x_i\in M$, on an invariant neighborhood $U\subset M$ of it there exists an equivariant coordinate system $z_i=(z_{i,1},z_{i,2})\in \C^2\cong\R^4$ with origin at $x_i$, such that for any $[t_1v_i+t_2v_{i+1}]\in T^2$ we have
    \[
        [t_1v_i+t_2v_{i+1}](z_{i,1},z_{i,2})=(\e^{\sqrt{-1}t_1}z_{i,1},\e^{\sqrt{-1}t_2}z_{i,2}),
    \]
    together with $p^{-1}(\gamma_i)\cap U=\{z_{i,1}=0\},p^{-1}(\gamma_{i+1})\cap U=\{z_{i,2}=0\}$.
    \label{conner}
    \qed
\end{lemma}

\begin{lemma}
    Let $x\in p^{-1}(\interior\gamma_i)$. Then near $x$ there exists a three-dimensional submanifold $S$ transverse to the orbit $T^2(x)=KH_i(x)=K(x)$, and local coordinates $(s,\zeta)\in I\times D^2$ on $S$ (in fact, $S$ is precisely the slice of the orbit $T^2(x)$ in $M$ at $x$), such that the action of $T^2_x=S^1_{v_i}\eqqcolon H_i$ on $S$ is
    \[[tv_i](s,\zeta)=(s,\e^{\sqrt{-1}t}\zeta).\]
    Moreover, if we write $\zeta$ in the polar-coordinate form $\zeta=\rho\e^{\sqrt{-1}\phi}$, and denote by $\tau\in (-\delta_0,\delta_0)\subset K$ the parameter of $K$, then we also obtain local coordinates $(s,\rho,\phi,\tau)\in I\times D^2\times (-\delta_0,\delta_0)$ on $M$ near $x$, such that in these coordinates the quotient map $\pi_K$ can be written as
    \[\pi_K(s,\rho,\phi,\tau)=(s,\rho,k_i\phi).\]
    In particular, we have the angle relation $\pi_K^*\d\psi=k_i\d\phi$\footnote{There may be a difference of sign here; however, without loss of generality, we can always achieve this by adjusting the sign of $v_i$ (note that this operation does not change the definition of $H_i$).}.
    \label{angle}
    \qed
\end{lemma}

In the next few sections, we begin the construction of the desired metric. First, near each fixed point $x_i$ in $M$, we choose a sufficiently small neighborhood $D_i$ such that the different $D_i$ are mutually disjoint and each $D_i\cong D^4$. Now, using the results of \cite{OrlikRaymond1970}, we can choose a suitable homeomorphism $F:M/K\cong S^3$ such that $F\circ\pi_K(D_i)=B_r(p_i)$, where $B_r(p_i)$ denotes the set of points whose distance (in the sense of the standard metric) from the center $p_i$ does not exceed $r$. In addition, we require this homeomorphism to be compatible with the parameter relations in Lemma \ref{angle} (that is, the parameters $s$ and $\rho$ on $S^3$ are compatible with the meaning of the slice coordinates in Lemma \ref{angle}, and the action of $T^2/K$ on $S^3$ corresponds exactly to the rotation in $\psi$). Furthermore, the zero point of the orbit angles in $M$ is defined by the $T^2$-coordinates in $(B\times T^2)/\sim$. In what follows, unless otherwise specified, we will omit the homeomorphism $F$, and all other parameter coordinates appearing later are, by default, identified via $F$.

The order of our construction is as follows: on $F\circ \pi_K(M\setminus\bigcup\interior D_i)=S^3\setminus\bigcup\interior B_r(p_i)$ we construct a $T^2/K$-invariant metric of positive Ricci curvature, and use it as the cornerstone to construct the desired metric on $M\setminus\bigcup \interior D_i$; on the other hand, we directly construct metrics on the $D_i$ satisfying the required conditions, smoothly glue the metric on $D_i$ to the metric on $M\setminus\bigcup \interior D_i$, and finally verify that the glued metric still satisfies the required conditions.

However, it is not easy to construct the metric on $S^3\setminus\bigcup \interior B_r(p_i)$ all at once. Therefore we also construct the metric on $S^3\setminus\bigcup \interior B_r(p_i)$ in two parts: we choose an $R>r$, still requiring the $B_R(p_i)$ to be mutually disjoint; we first construct a metric satisfying the required conditions on $S^3\setminus\bigcup \interior B_R(p_i)$ (which we call the ``core part'' in what follows), then construct a metric satisfying the required conditions on $\bigcup(B_R(p_i)\setminus \interior B_r(p_i))$ (which we call the ``neck part'' in what follows), and glue the metrics on these two parts together smoothly to obtain a metric $h$ on $S^3\setminus\bigcup \interior B_r(p_i)$. Roughly speaking, the reason for constructing the metric on $S^3\setminus\bigcup\interior B_r(p_i)$ in two parts is that the metric on the neck can be glued more conveniently to the final $D_i$, while the metric on the core side resolves the compatibility problem, caused by the index $i$, between the metrics near the different $B_r(p_i)$. In the next two sections we will give the concrete constructions of the metrics on the core part and on the neck part, respectively.

Next, in Section 5 of the paper, we will construct a function $l$ on $M\setminus\interior D$, and thereby construct the metric $g_{\mathrm{ext}}=\pi_K^*h+l^2\eta^2$ on $M\setminus\interior D$, where $\pi_K^*h$ represents the metric in the directions perpendicular to the $K$-orbits, and $l\eta$ is a one-form representing the metric in the direction of the $K$-orbits. After verifying that such a $g_{\mathrm{ext}}$ is indeed a $T^2$-invariant metric of positive Ricci curvature, we give a lower bound estimate for the second fundamental form of the boundary with respect to this metric. Finally, in Section 6 of the paper, we will apply a conformal modification to the auxiliary metric $g_{i,\ep}$ on $D_i$ to obtain a metric $g_{D_i}$, and glue it with $g_{\mathrm{ext}}$ to obtain a $T^2$-invariant metric $g$ of positive Ricci curvature on $M$.

\section{Construction of the metric on the core part}

In this section we will prove:

\begin{proposition}
    On the core part there exists a metric $h_{\mathrm{core}}$ such that the sectional curvature of the core part with respect to this metric is positive (and hence it naturally has positive Ricci curvature). Moreover, this metric also satisfies
    \[
        K_{h_{\mathrm{core}}}|_{\partial B_R(p_i)}\geq 1+\kappa, \qquad \II_{h_{\mathrm{core}}}\geq-h_{\mathrm{core}}|_{\partial B_R(p_i)},
    \]

    where $K_{h_{\mathrm{core}}}|_{\partial B_R(p_i)}$ denotes the Gaussian curvature of ${\partial B_R(p_i)}$, $\kappa\coloneqq\frac12\tan^2 R>0$, and $\II_{h_{\mathrm{core}}}$ denotes the second fundamental form of ${\partial B_R(p_i)}$ in the core part.
    \label{core}
\end{proposition}

First, near $\gamma_i$ we consider the metric

\[h_0=\d\rho^2+\cos^2\rho \d s^2+P_i^2(\sin\rho)\d\psi^2.\]

For convenience, in what follows we write $y=\sin\rho$ and $y_*=\sin R$. Using the method of moving frames, we can immediately compute that the sectional curvatures of $S^3$ on the core part are
\begin{align*}
    \sec(\partial_\rho,\partial_s)&=1,\\
    \sec(\partial_\rho,\partial_\psi)&=\frac{yP'_i(y)-P_i''(y)(1-y^2)}{P_i(y)},\\
    \sec(\partial_s,\partial_\psi)&=\frac{yP_i'(y)}{P_i(y)},
\end{align*}
and the curvature operator is diagonal in the basis formed by the above three coordinate 2-planes. Hence, we only need $P_i$ to be a strictly increasing concave function in order to guarantee that the sectional curvature is positive. However, in order for $h_0$ to eventually be restored to a smooth metric on the corresponding part of $M$, we also need to impose the following two requirements:

\begin{enumerate}[label=(\roman*), leftmargin=*, nosep]
    \item In the region where $y$ is close to $0$, $P_i(y)=y/k_i$: by Lemma \ref{angle} above, we have already shown that near $\gamma_i$ we have the parameter relation $k_i\d\phi=\pi_K^*\d\psi$, and therefore
    \[\pi_K^*h_0=\d\rho^2+\cos^2\rho \d s^2+k_i^2P_i^2(\sin\rho)\d\phi^2.\]
    Hence our first requirement guarantees that $\pi_K^*h_0$ is smooth near $\rho=0$.

    \item In the region where $y$ is larger, all the $P_i$ are taken to be a common function $\tau P$ independent of the index $i$, where
    \[P(y)=y+\frac{y_*}{4}(y_*^2-y^2),\qquad y\in[0,1].\]
    Clearly $P(y)$ is a monotonically increasing concave function. Here $\tau<\frac{1}{\max_i {k_i}}$ is a sufficiently small positive constant such that the abscissa of the intersection point of $y/k_i$ and $\tau P$ lies in $(0,y_*)$. The meaning of this requirement is that the metrics $h_0$ defined near the different $\gamma_i$ are compatible with one another, so that they can be pieced together into a global metric on $S^3\setminus\bigcup \interior B_R(p_i)$ (see the figure below for an illustration).
\end{enumerate}

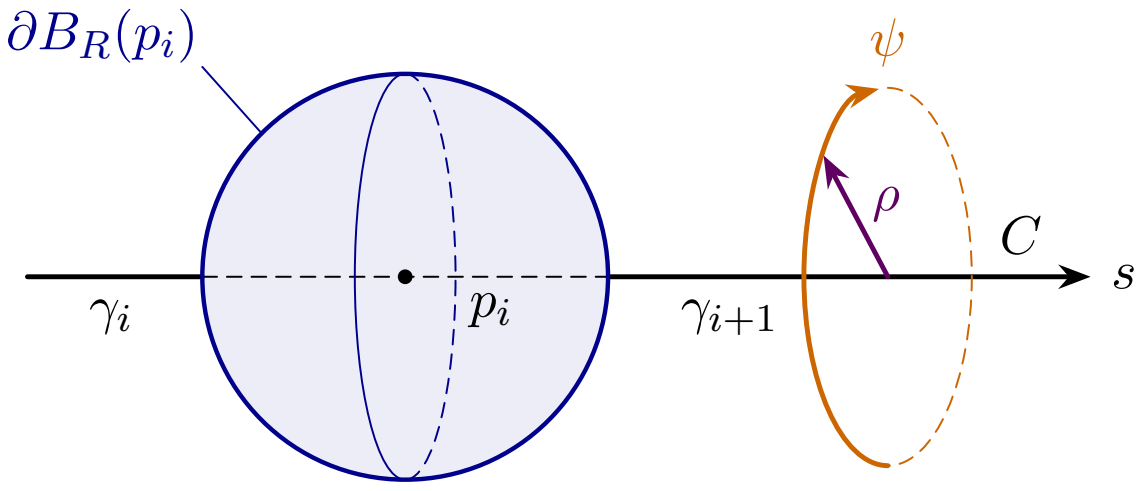
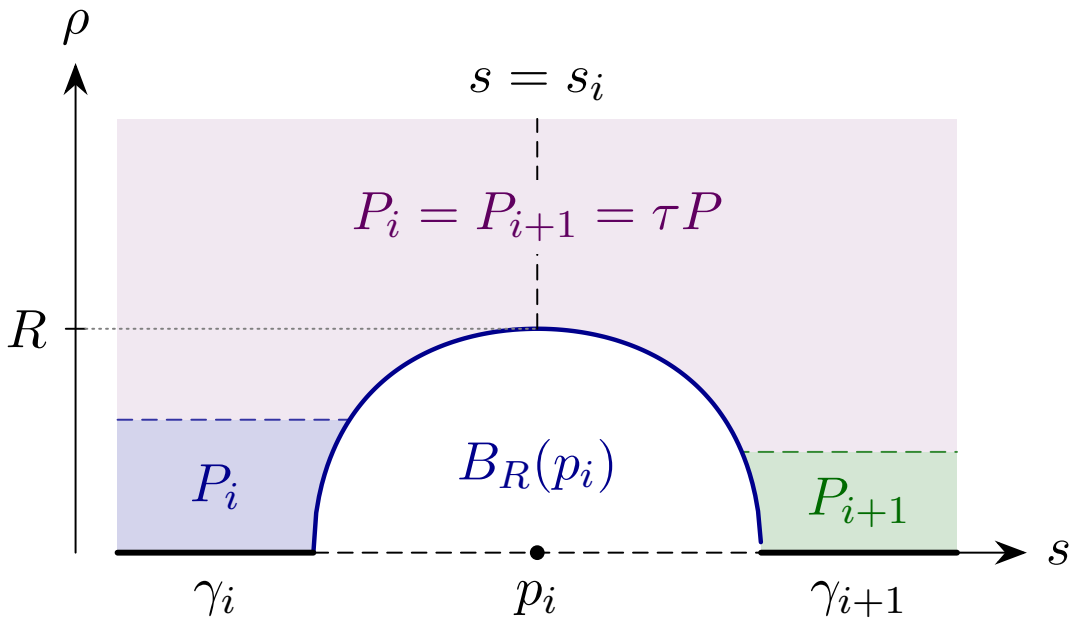
\begin{center}
    \resizebox{0.88\textwidth}{!}{%
        \begin{tikzpicture}[>={Stealth[length=2.3mm]},line cap=round,line join=round]
          \colorlet{cball}{blue!55!black}
          \colorlet{cpsi}{orange!80!black}
          \colorlet{crho}{violet!75!black}
          \colorlet{cnext}{green!42!black}
          \begin{scope}
            \fill[cball!7] (-0.9,0) circle [radius=1.45];
            \draw[line width=1pt] (-3.6,0) -- (-2.35,0);
            \draw[densely dashed] (-2.35,0) -- (0.55,0);
            \draw[line width=1pt,->] (0.55,0) -- (4.0,0) node[right] {$s$};
            \draw[cball,line width=0.9pt] (-0.9,0) circle [radius=1.45];
            \draw[cball,densely dashed] (-0.9,1.45) arc [start angle=90,end angle=-90,x radius=0.36,y radius=1.45];
            \draw[cball] (-0.9,1.45) arc [start angle=90,end angle=270,x radius=0.36,y radius=1.45];
            \fill (-0.9,0) circle [radius=1.5pt];
            \node[anchor=north west,inner sep=1.5pt] at (-0.50,-0.06) {$p_i$};
            \draw[cball,thin] (-1.93,1.03) -- (-2.35,1.5) node[above left=-3pt] {$\partial B_R(p_i)$};
            \draw[cpsi,densely dashed] (2.55,1.35) arc [start angle=90,end angle=-90,x radius=0.6,y radius=1.35];
            \draw[cpsi,line width=1pt,->] (2.55,-1.35) arc [start angle=270,end angle=96,x radius=0.6,y radius=1.35];
            \node[cpsi,above] at (2.55,1.37) {$\psi$};
            \draw[crho,line width=1pt,->] (2.55,0) -- (2.090,0.868);
            \node[crho,anchor=west,inner sep=2pt] at (2.36,0.52) {$\rho$};
            \node[below] at (-3.0,-0.03) {$\gamma_i$};
            \node[below] at (1.42,-0.03) {$\gamma_{i+1}$};
            \node[above] at (3.5,0.03) {$C$};
            \node at (0.2,-2.15) {(a).\ \ coordinates $(s,\rho,\psi)$ near $C$};
          \end{scope}
          \begin{scope}[shift={(8.75,-1.5)}]
            \def\figR{1.6}   
            \def\figW{3.0}   
            \def\figH{3.1}   
            \fill[crho!9] (-\figW,0) rectangle (\figW,\figH);
            \fill[cball!17] (-\figW,0) rectangle (0,0.95);
            \fill[cnext!17] (0,0) rectangle (\figW,0.72);
            \draw[cball!80,densely dashed] (-\figW,0.95) -- (0,0.95);
            \draw[cnext!80,densely dashed] (0,0.72) -- (\figW,0.72);
            \fill[white] plot[domain=-\figR:\figR,samples=161]
                (\x,{2*rad(acos(min(1,cos(deg(0.8))/cos(deg(\x/2)))))}) -- (\figR,-0.03) -- (-\figR,-0.03) -- cycle;
            \draw[cball,line width=0.9pt] plot[domain=-\figR:\figR,samples=161]
                (\x,{2*rad(acos(min(1,cos(deg(0.8))/cos(deg(\x/2)))))});
            \node[cball] at (0,0.62) {$B_R(p_i)$};
            \draw[line width=1.2pt] (-\figW,0) -- (-\figR,0);
            \draw[line width=1.2pt] (\figR,0) -- (\figW,0);
            \draw[densely dashed] (-\figR,0) -- (\figR,0);
            \draw[->] (\figW,0) -- (\figW+0.5,0) node[right] {$s$};
            \fill (0,0) circle [radius=1.5pt] node[below=2pt] {$p_i$};
            \node[below=2pt] at (-2.3,0) {$\gamma_i$};
            \node[below=2pt] at (2.3,0) {$\gamma_{i+1}$};
            \draw[->] (-\figW-0.3,0) -- (-\figW-0.3,\figH+0.4) node[above] {$\rho$};
            \draw (-\figW-0.37,\figR) -- (-\figW-0.23,\figR);
            \node[left] at (-\figW-0.37,\figR) {$R$};
            \draw[gray,densely dotted] (-\figW-0.23,\figR) -- (0,\figR);
            \draw[densely dashed] (0,\figR) -- (0,\figH);
            \node[above] at (0,\figH) {$s=s_i$};
            \node[cball] at (-2.3,0.47) {$P_i$};
            \node[cnext] at (2.3,0.36) {$P_{i+1}$};
            \node[crho,fill=crho!9,inner sep=2.5pt] at (0,2.4) {$P_i=P_{i+1}=\tau P$};
            \node at (0.1,-0.65) [below] {(b).\ \ the section after fixing $\psi$};
          \end{scope}
        \end{tikzpicture}%
    }
\end{center}

It is evident that $\tau P(0)>0=0/k_i$; therefore, a natural construction strategy is to define
\[
    \widetilde{P_i}(y)=\min\left\{\frac{y}{k_i},\tau P(y)\right\}= \frac{1}{2} \left[ \frac{y}{k_i} + \tau P(y) - \left| \frac{y}{k_i} - \tau P(y) \right| \right].
\]
However, the function $\widetilde{P_i}$ constructed in this way is not smooth. For this reason we need to introduce a ``smoothed absolute value'' function $\chi_\delta(t):\R\to \R$, where $\delta>0$ is a sufficiently small constant. Here $\chi_\delta$ is a smooth function with the following properties: $\chi_\delta(t)=|t|$ when $|t|>\delta$, and on its whole domain we always have $\chi_\delta(t)\geq |t|$ as well as $|\chi'_\delta|\leq1,\chi''_\delta\geq0$. Our final $P_i(y)$ will be defined by
\[
    P_i(y) = \frac{1}{2} \left[ \frac{y}{k_i} + \tau P(y) - \chi_\delta \left( \frac{y}{k_i} - \tau P(y) \right) \right], \quad 0 \le y \le 1.
\]

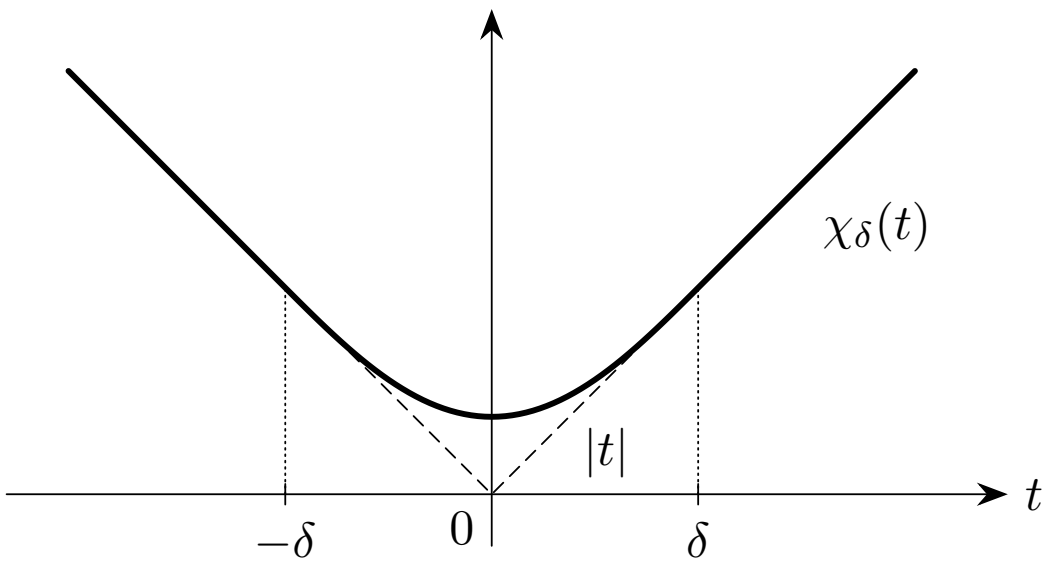
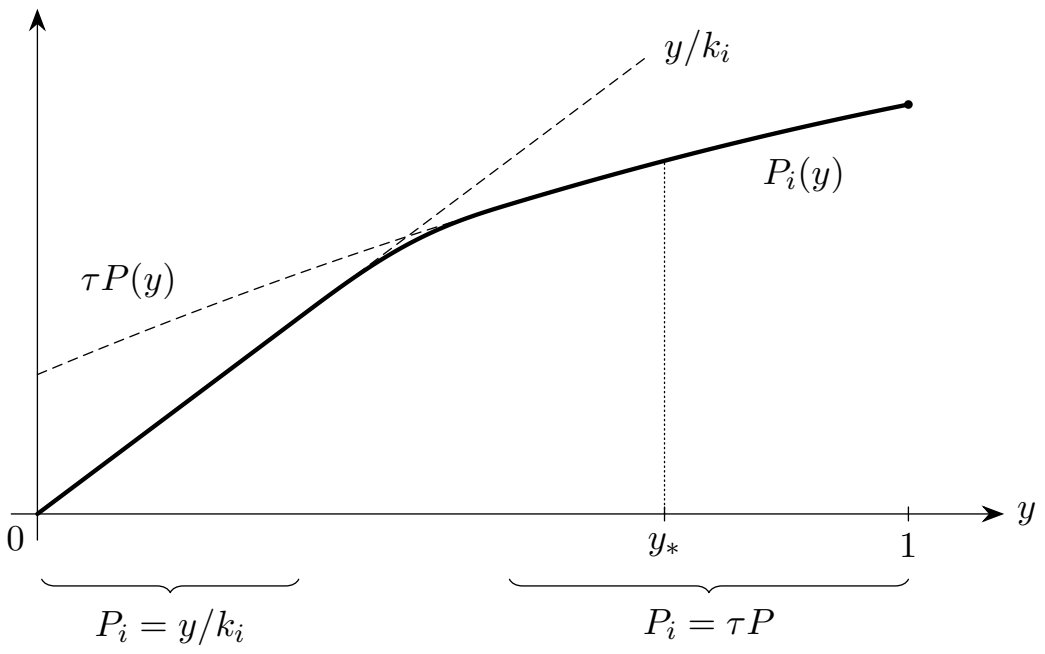
\begin{figure}[h!]
    \centering
    \begin{minipage}[c]{0.40\textwidth}
        \centering
        \resizebox{\linewidth}{!}{%
        \begin{tikzpicture}[x=1.6cm,y=1.6cm,>={Stealth[length=2.4mm]},line cap=round,line join=round]
  \draw[->] (-2.35,0) -- (2.5,0) node[right] {$t$};
  \draw[->] (0,-0.25) -- (0,2.35);
  \draw[densely dashed] (-1,1) -- (0,0) -- (1,1);
  \draw[line width=1.3pt] (-2.05,2.05) -- (-1,1)
     -- plot[domain=-1:1,samples=61] (\x,{(3+6*(\x)^2-(\x)^4)/8}) -- (2.05,2.05);
  \draw[densely dotted] (-1,0) -- (-1,1)  (1,0) -- (1,1);
  \draw (-1,0.05) -- (-1,-0.05) node[below] {$-\delta$};
  \draw (1,0.05) -- (1,-0.05) node[below] {$\delta$};
  \node[below left] at (0,0) {$0$};
  \node[anchor=north west] at (1.52,1.50) {$\chi_\delta(t)$};
  \node[anchor=west] at (0.36,0.20) {$|t|$};
\end{tikzpicture}}
    \end{minipage}\hspace{0.06\textwidth}
    \begin{minipage}[c]{0.40\textwidth}
        \centering
        \resizebox{\linewidth}{!}{%
        \begin{tikzpicture}[x=9.2cm,y=9.2cm,>={Stealth[length=2.4mm]},line cap=round,line join=round,
  declare function={
    flin(\y) = 0.75*\y;                           
    fcom(\y) = 0.16+0.42*\y-0.11*(\y)^2;          
    fchi(\t) = (abs(\t)<0.05) ? 0.05*(3+6*(\t/0.05)^2-(\t/0.05)^4)/8 : abs(\t);  
    fP(\y)   = 0.5*(flin(\y)+fcom(\y)-fchi(flin(\y)-fcom(\y)));                  
  }]
  \draw[->] (-0.03,0) -- (1.11,0) node[right] {$y$};
  \draw[->] (0,-0.03) -- (0,0.58);
  \draw[densely dashed] (0,0) -- (0.70,{flin(0.70)});
  \draw[densely dashed] plot[domain=0:1,samples=41] (\x,{fcom(\x)});
  \draw[line width=1.3pt] plot[domain=0:1,samples=201] (\x,{fP(\x)});
  \fill (1,{fP(1)}) circle [radius=1.3pt];
  \draw[densely dotted] (0.72,0) -- (0.72,{fcom(0.72)});
  \draw (0.72,0.008) -- (0.72,-0.008) node[below] {$y_*$};
  \draw (1,0.008) -- (1,-0.008) node[below] {$1$};
  \node[below left] at (0,0) {$0$};
  \node[anchor=south west] at (0.035,0.232) {$\tau P(y)$};
  \node[anchor=west] at (0.705,0.535) {$y/k_i$};
  \node[anchor=north] at (0.88,0.425) {$P_i(y)$};
  \draw[decorate,decoration={brace,mirror,amplitude=4pt}] (0.005,-0.075) -- (0.300,-0.075)
     node[midway,below=5pt] {$P_i=y/k_i$};
  \draw[decorate,decoration={brace,mirror,amplitude=4pt}] (0.542,-0.075) -- (1.0,-0.075)
     node[midway,below=5pt] {$P_i=\tau P$};
\end{tikzpicture}}
    \end{minipage}
\end{figure}

Here we require $0<\delta<\min\left\{\tau P(0),\min_i\left(\frac{y_*}{k_i}-\tau P(y_*)\right)\right\}$, so that $P_i$ is still $y/k_i$ near $y=0$ and still $\tau P$ near $y=y_*$. Clearly $P_i$ is still a monotonically increasing concave function, so we have positive sectional curvature, and hence naturally also positive Ricci curvature. We now compute the Gaussian curvature of the restriction of $h_0$ to $\partial B_R(p_i)$ as well as its second fundamental form.

We first look at the Gaussian curvature of $h_0$ on $\partial B_R(p_i)$. The sphere $\partial B_R(p_i)$ meets $C$ in two points, and we regard these two points as the two poles of the sphere $\partial B_R(p_i)\cong S^2$; then the $\psi$-direction is exactly the direction of the parallels of this sphere. We can therefore naturally define $\theta_{i,1}=\theta_{i,1}(s,\rho)\in[0,\pi]$ to be the coordinate along the meridians of the sphere, so that $(\theta_{i,1},\psi)$ gives coordinates on this sphere away from the two poles. We let the point $\theta_{i,1}=0$ correspond to $\partial B_R(p_i)\cap \gamma_{i}$, and the point $\theta_{i,1}=\pi$ correspond to $\partial B_R(p_i)\cap\gamma_{i+1}$.
By computation we find that $h_0|_{\partial B_R(p_i)}$ can be expressed in the coordinates $(\theta_{i,1},\psi)$ as $h_0|_{\partial B_R(p_i)}=y_*^2\,\d\theta_{i,1}^2+\widehat{G}_i^2(\theta_{i,1})\d\psi^2$, where
\[
    \widehat{G}_i(\theta_{i,1})=\begin{cases}
        P_i(y_*\sin\theta_{i,1}), & 0\le\theta_{i,1}\le\frac{\pi}{2}, \\[1mm]
        P_{i+1}(y_*\sin\theta_{i,1}), & \frac{\pi}{2}\le\theta_{i,1}\le\pi
    \end{cases}.
\]
In this way, we can compute that the Gaussian curvature of $\partial B_R(p_i)$ is $K=-\frac{\widehat{G}_i''}{y_*^2\widehat{G}_i}$. Near $\gamma_i$, using $y=\sin\rho=y_*\sin\theta_{i,1}$, it can be written as $K=\frac{yP_i'(y)-(y_*^2-y^2)P_i''(y)}{y_*^2P_i(y)}$, and similarly near $\gamma_{i+1}$. We now claim:

\begin{lemma}
    Let $K$ denote the Gaussian curvature obtained from the restriction of $h_0$ to $\partial B_R(p_i)$. Then this Gaussian curvature has the lower bound $K\ge\cot^2R+\frac12$.
\end{lemma}

\begin{proof}
    We only discuss the situation near $\gamma_i$; the situation near $\gamma_{i+1}$ is entirely analogous. First, since $\cot^2R=\frac{1-y_*^2}{y_*^2}$, the inequality to be proved is equivalent to
    \[
        -\left(1-\frac{y^2}{y_*^2}\right)P_i''
        +\frac{y}{y_*^2}P_i'
        -\left(\frac1{y_*^2}-1\right)P_i
        \ge \frac12P_i.
    \]
    Define the differential operator $\mathcal{L}(f)\coloneqq-\left(1-\frac{y^2}{y_*^2}\right)f''+\frac{y}{y_*^2}f'-\left(\frac1{y_*^2}-1\right)f$; then we only need $\mathcal{L}(P_i)\geq \frac{1}{2}P_i$, which we verify in turn:

    \begin{enumerate}[label=(\roman*), leftmargin=*, nosep]
        \item When $y$ is close to $0$, $P_i(y)=y/k_i$, and in this case $\mathcal{L}(P_i)=\frac{y}{k_iy_*^2}-(\frac{1}{y_*^2}-1)\frac{y}{k_i}=\frac{y}{k_i}\geq \frac{y}{2k_i}=\frac{1}{2}P_i$.

        \item When $y$ is larger, $P_i(y)=\tau P(y)$; since $\mathcal{L}$ is linear, we only need to verify $\mathcal{L}(P)-\frac{1}{2}P\geq0$. In fact, this is also the motivation for the specific expression of $P$ that we defined earlier. A direct computation gives
        \[
            \begin{aligned}
                \mathcal{L}P-\frac12P&=\frac{2y_*^2-6y^2-y_*^2y^2+4y_*y+y_*^4}{8y_*}\\
                &=\frac{(y_*-y)\bigl[(6+y_*^2)y+y_*(2+y_*^2)\bigr]}{8y_*}.
            \end{aligned}
        \]
        On the sphere $\partial B_R(p_i)$ we have $y=y_*\sin\theta_{i,1}\in[0,y_*]$, and therefore $\mathcal{L}(P_i)\geq\frac{1}{2}P_i$ holds in this part as well.

        \item Finally we look at the connecting part; this part follows directly from the fact that the first two parts hold. Indeed, if we temporarily write $f(y)=y/k_i,g(y)=\tau P(y)$, and set $\lambda=\frac{1-\chi_\delta'(f-g)}2\in[0,1]$,
        then we have $P_i'=\lambda f'+(1-\lambda)g'$ and
        \[
            \begin{aligned}
                P_i''&=\lambda f''+(1-\lambda)g''-\frac12\chi_\delta''(f-g)(f'-g')^2\\
                &\leq\lambda f''+(1-\lambda)g''.
            \end{aligned}
        \]
        On the other hand, since $\chi_\delta(t)\geq|t|$, we also have $P_i\leq\min\{f,g\}\leq\lambda f+(1-\lambda)g$. Substituting the above estimates, we obtain
        \[
            \begin{aligned}
                \mathcal{L}P_i&\ge \lambda \mathcal{L}f+(1-\lambda)\mathcal{L}g\\
                &\ge \frac12\bigl[\lambda f+(1-\lambda)g\bigr]\\
                &\ge \frac12P_i.
            \end{aligned}
        \]
    \end{enumerate}
\end{proof}

We now turn to the estimate of the second fundamental form. Let $s_i$ be the parameter of $p_i$ on the axis circle $C$, i.e., $p_i=(\cos s_i,\sin s_i,0,0)\in S^3\subset \R^4$. For $q=(\cos\rho\cos s,\cos\rho\sin s,\sin\rho\cos\psi,\sin\rho\sin\psi)\in S^3\subset \R^4$, a direct computation gives $p_i\cdot q=\cos\rho\cos(s-s_i)$. Thus, if we temporarily write $f(\rho,s)=\cos\rho\cos(s-s_i)$, then $\partial B_R(p_i)=\{f=\cos R\}$, and the direction in which $f$ increases points to the outside of the core part; hence $\nabla f/|\nabla f|$ is the outward unit normal vector of $\partial B_R(p_i)$ with respect to the core part. Therefore, for any tangent vectors $X,Y$ on $\partial B_R(p_i)$, we use the equivalent expression of the second fundamental form
\[
    \II(X,Y)=\frac{\Hess(f)(X,Y)}{|\nabla f|}.
\]
A direct computation gives $\Hess f|_{\partial B_R(p_i)}=-f\left[y_*^2\,\d\theta_{i,1}^2+yP_j(y)P_j'(y)\,\d\psi^2\right]$ and $|\nabla f|^2=1-f^2$.
Since $\partial B_R(p_i)=\{f=\cos R\}$, if we let $e_{\theta_{i,1}},e_{\psi}$ be the unit tangent vectors on $\partial B_R(p_i)$ along the $\theta_{i,1}$ and $\psi$ directions, substituting the results just obtained gives
\[
    \II(e_{\theta_{i,1}},e_{\theta_{i,1}})=-\cot R,\qquad \II(e_{\theta_{i,1}},e_{\psi})=0,\qquad \II(e_{\psi},e_{\psi})=-\cot R\frac{yP_j'(y)}{P_j(y)},
\]
where $j=\begin{cases}
    i\quad & 0\leq\theta_{i,1}\leq\pi/2 \\
    i+1\quad & \pi/2\leq\theta_{i,1}\leq \pi
\end{cases}$.

From $P_j(0)=0,P_j'(y)>0$ and $P_j''(y)\leq0$ we obtain
\[
    P_j(y)=\int_0^yP_j'(t)\,\d t\ge yP_j'(y)>0.
\]
Therefore $\displaystyle 0\leq\dfrac{yP_j'(y)}{P_j(y)}\leq 1$, and hence $\II\geq-\cot R\,h_0|_{\partial B_R(p_i)}$.

Finally, after a normalization of $h_0$ we obtain the metric required in Proposition \ref{core}:
\begin{proof}[Proof of Proposition \ref{core}]
    Let $h_{\mathrm{core}}=\cot^2 R\,h_0$. Clearly $h_{\mathrm{core}}$ still has positive sectional curvature, and by the scaling properties of the metric we obtain the proposition.
\end{proof}

\section{Construction of the metric on the neck part}

We now set out to construct the metric $h_{\mathrm{neck},i}$ on the neck $B_R(p_i)\setminus\interior B_r(p_i)$. The neck part has boundary $\partial B_r(p_i)\cup\partial B_R(p_i)$, and we want the neck metric that we construct to be a prescribed metric on each of these two boundaries. On the boundary $\partial B_R(p_i)$, in order to be able to carry out the final gluing, we require at least that $h_{\mathrm{neck},i}|_{\partial B_R(p_i)}=h_{\mathrm{core}}|_{\partial B_R(p_i)}\eqqcolon h_{i,1}$. On the other boundary $\partial B_r(p_i)$, in order to facilitate the final gluing with the small ball $D_i$, we let $h_{i,0}(r)$ be the quotient metric induced by the standard Euclidean metric under $\pi_K$, and we want $h_{\mathrm{neck},i}|_{\partial B_r(p_i)}=h_{i,0}(r)$. More specifically, we consider the equivariant coordinates $(z_{i,1},z_{i,2})$ near the fixed point $x_i$ given by Lemma \ref{conner}, and on $\partial D_i$ we consider the standard Euclidean metric $g_E=|\d z_{i,1}|^2+|\d z_{i,2}|^2$. Since $F\circ \pi_K(\partial D_i)=\partial B_r(p_i)$, the metric $g_E$ induces, via $\pi_K$, a quotient metric on $\partial B_r(p_i)$, which we denote by $h_{i,0}(r)$.

Write $w=a_iv_i+b_iv_{i+1}$. Taking determinants and using the primitivity of $w$, we obtain $|a_i|=k_{i+1},|b_i|=k_i$ and $\gcd(a_i,b_i)=1$. If we write $\partial D_i$ as $\partial D_i=\{(z_{i,1},z_{i,2})\,|\,|z_{i,1}|^2+|z_{i,2}|^2=r^2\}$ and introduce the polar coordinate system $z_{i,1}=r\sin\frac{\theta_{i,0}}{2}\e^{\sqrt{-1}\alpha_i},z_{i,2}=r\cos\frac{\theta_{i,0}}{2}\e^{\sqrt{-1}\beta_i}$\footnote{Note that the point $\theta_{i,0}=0$ corresponds to $\partial B_r(p_i)\cap\gamma_i$, while the point $\theta_{i,0}=\pi$ corresponds to $\partial B_r(p_i)\cap \gamma_{i+1}$, which is consistent with our convention on the core part (this is also why, when taking the polar coordinates of $z_{i,1}$ above, we put a factor of $1/2$ in front of $\theta_{i,0}$).}, then $g_E|_{\partial D_i}=r^2(\frac14\,\d\theta_{i,0}^2+\sin^2\frac{\theta_{i,0}}{2}\,\d\alpha_i^2+\cos^2\frac{\theta_{i,0}}{2}\,\d\beta_i^2)$, and the action of $K$ on $\partial D_i$ is simply
\[[tw](\theta_{i,0},\alpha_i,\beta_i)=(\theta_{i,0},\alpha_i+a_it,\beta_i+b_it).\]

We have the following lemma:
\begin{lemma}
    Restricted to $\partial D_i$, $\pi_K$ can be written as
    \[
        \begin{gathered}
            \pi_K:\partial D_i\to\partial B_r(p_i)\\
            (\theta_{i,0},\alpha_i,\beta_i)\mapsto(\theta_{i,0},\psi),
        \end{gathered}
    \]
    and the angles $\psi,\alpha_i$ and $\beta_i$ satisfy the relation $(\pi_K^*\d\psi)^2=(b_i\d\alpha_i-a_i\d\beta_i)^2$.
    \label{7}
\end{lemma}

\begin{proof}
    First, $\theta_{i,0}$ is uniquely determined by $|z_{i,1}|$ and $|z_{i,2}|$, and $K$ does not change these two quantities, so $\pi_K$ does not change $\theta_{i,0}$.

    Observe that $\alpha_i$ corresponds to the parameter of $S^1_{v_i}$, while $\psi$ corresponds to the parameter of $T^2/K$. The composite map $S^1_{v_i}\hookrightarrow T^2\to T^2/K$, as an endomorphism of $S^1$, must send the parameter $\alpha_i$ of $S^1_{v_i}$ to some $d_i\alpha_i$, where $d_i\in\Z$ is the degree of this map; similarly, the image of $\beta_i$ in $T^2/K$ is $d_i'\beta_i$ for some $d_i'\in\Z$. Moreover, since for any $t\in\R$ the image of $[tw]=[(ta_i)v_i+(tb_i)v_{i+1}]$ in $T^2/K$ is $[t(a_id_i+b_id_i')]=0$, we have $a_id_i+b_id_i'=0$. Combined with $\gcd(a_i,b_i)=1$, this shows that the image of $(\alpha_i,\beta_i)$ in $T^2/K$ is $N_i(b_i\alpha_i-a_i\beta_i)$ for some $N_i\in\Z$. Finally, using $|\ker (S^1_{v_i}\to T^2/K)|=|S^1_{v_i}\cap K|=|\det(v_i,w)|=k_i=|b_i|$, we see that $|d_i|=|b_i|$, hence $|N_i|=1$, and we thus obtain the equality in the lemma.
\end{proof}

Denote the vector field generated by $K$ on $\partial D_i$ by $V\coloneqq a_i\partial_{\alpha_i}+b_i\partial_{\beta_i}$, we have $|V|^2_{g_E}=r^2(a_i^2\sin^2\frac{\theta_{i,0}}{2}+b_i^2\cos^2\frac{\theta_{i,0}}{2})$. For a tangent vector $X$ of $\partial D_i$, its component perpendicular to the $K$-orbit is
$X^{\perp}\coloneqq X-\frac{g_E(X,V)}{|V|^2_{g_E}}V$, and the quotient metric $h_{i,0}(r)$ is defined by
\[
    \begin{aligned}
        h_{i,0}(r)(\d\pi_K X,\d\pi_K Y)&\coloneqq g_E(X^{\perp},Y^{\perp})\\
        &=g_E(X,Y)-\frac{g_E(X,V)g_E(Y,V)}{g_E(V,V)}\\
        &=\left[g_E-\frac{g^2_E(V,\cdot)}{|V|^2_{g_E}}\right](X,Y).
    \end{aligned}
\]
Here $g_E(V,\cdot)\coloneqq V^{\flat}=r^2(a_i\sin^2\frac{\theta_{i,0}}{2}\d\alpha_i+b_i\cos^2\frac{\theta_{i,0}}{2}\d\beta_i)$; substituting this into the formula above, we obtain
\[
    \pi_K^*h_{i,0}(r)=\frac{r^2}{4}\left[\d\theta_{i,0}^2+\frac{\sin^2\theta_{i,0}(b_i\d\alpha_i-a_i\d\beta_i)^2}{k_i^2\cos^2\frac{\theta_{i,0}}2+k_{i+1}^2\sin^2\frac{\theta_{i,0}}2}\right],
\]
and then, using the parameter relation in Lemma \ref{7}, we get
\[
    h_{i,0}(r)=\frac{r^2}{4}\left[\d\theta_{i,0}^2+\frac{\sin^2\theta_{i,0}\d\psi^2}{F^2_i(\theta_{i,0})}\right],
\]
where $F_i(\theta_{i,0})\coloneqq \sqrt{a_{i}^2\sin^2\frac{\theta_{i,0}}2+b_i^2\cos^2\frac{\theta_{i,0}}2}$.

For uniformity of notation and for convenience in the subsequent construction of the metric, we perform a simple change of the coordinates $(\theta_{i,1},\psi)$ and $(\theta_{i,0},\psi)$ on $\partial B_R(p_i)$ and $\partial B_r(p_i)$. Let $\Area_{i,1}(\theta_{i,1})$ denote the area, with respect to the metric $h_{i,1}$, of the set of points on $\partial B_R(p_i)$ whose colatitude value does not exceed $\theta_{i,1}$, let $A_{i,1}=\frac{\Area_{i,1}(\pi)}{4\pi}=\frac{\Area(\partial B_R(p_i))}{4\pi}$, and set
\[\xi_{i,1}(\theta_{i,1})=-1+\frac{\Area_{i,1}(\theta_{i,1})}{2\pi A_{i,1}}\in[-1,1].\]
The function $\xi_{i,0}=\xi_{i,0}(\theta_{i,0})$ can be defined similarly.

Now we regard the neck as $[0,T]\times S^2$, and require that $\{0\}\times S^2$ correspond to $\partial B_r(p_i)$ and that $\{T\}\times S^2$ be regarded as $\partial B_R(p_i)$. Now, for any $t\in[0,T]$, we use $S^2\cong([-1,1]\times S^1)/\sim$ to introduce coordinates $(\xi_i,\psi)$ on the sphere $\{t\}\times S^2$, where the $\xi_i\in[-1,1]$ direction corresponds to the direction of the meridians, the $\psi\in[0,2\pi)$ direction corresponds to the direction of the parallels, and the quotient relation means quotienting out the $S^1$ corresponding to $\xi_i=\pm1$. Thus $(t,\xi_i,\psi)$ becomes a coordinate system on the neck, with $\xi_i|_{t=0}=\xi_{i,0},\xi_i|_{t=T}=\xi_{i,1}$.

The advantage of this change of coordinates is that $h_{i,1}$ and $h_{i,0}(r)$ have similar expressions in the new coordinates. Specifically, we already know that $h_{i,1}=\cot^2 R \,h_0|_{\partial B_R(p_i)}=\cos^2R\,\d\theta_{i,1}^2+G_i(\theta_{i,1})^2\d\psi^2$, where
\[
    G_i(\theta_{i,1}):=\cot R\,\widehat G_i(\theta_{i,1})=
    \begin{cases}
        \cot R\,P_i(y_*\sin\theta_{i,1}), & 0\le\theta_{i,1}\le\pi/2, \\[1mm]
        \cot R\,P_{i+1}(y_*\sin\theta_{i,1}), & \pi/2\le\theta_{i,1}\le\pi.
    \end{cases}
\]
Therefore $\Area_{i,1}(\theta_{i,1})=2\pi\cos R\int_0^{\theta_{i,1}} G_i(v)\d v$; substituting this into the definition of $\xi_{i,1}$ gives $A_{i,1}\,\d\xi_{i,1}=\cos R\,G_i(\theta_{i,1})\,\d\theta_{i,1}$. Defining further $Q_{i,1}\bigl(\xi_{i,1}(\theta_{i,1})\bigr)\coloneqq\frac{G_i(\theta_{i,1})^2}{A_{i,1}}$, we can rewrite $h_{i,1}$ as (where at the end we have made the substitution $\xi_i|_{t=T}=\xi_{i,1}$)
\[
    h_{i,1}=A_{i,1}\left(\frac{\d\xi_i^2}{Q_{i,1}(\xi_i)}+Q_{i,1}(\xi_i)\d\psi^2\right).
\]
The treatment of the other end $h_{i,0}(r)=\frac{r^2}{4}\d\theta_{i,0}^2+\frac{r^2\sin^2\theta_{i,0}}{4F^2_i(\theta_{i,0})}\d\psi^2$ is similar. Since $\Area_{i,0}(\theta_{i,0})=\frac{\pi r^2}{2}\int_0^{\theta_{i,0}}\frac{\sin v}{F_i(v)}\,\d v$, we have $A_{i,0}(r)\,\d\xi_{i,0}=\frac{r^2\sin\theta_{i,0}}{4F_i(\theta_{i,0})}\,\d\theta_{i,0}$; defining further $Q_{i,0}\bigl(\xi_{i,0}(\theta_{i,0})\bigr)\coloneqq\frac{r^2\sin^2\theta_{i,0}}{4A_{i,0}(r)F^2_i(\theta_{i,0})}$, we rewrite $h_{i,0}(r)$ as
\[
    h_{i,0}(r)=A_{i,0}(r)\left(\frac{\d\xi_i^2}{Q_{i,0}(\xi_i)}+Q_{i,0}(\xi_i)\d\psi^2\right).
\]
In particular, note that $A_{i,0}(r)=r^2A_{i,0}(1)$, and therefore $Q_{i,0}$ does not depend on $r$.

\begin{lemma}
    We have $A_{i,1}\leq \frac{\pi\tau}{2}\cos^2R$, and hence $A_{i,1}\to 0$ as $\tau\to 0$.
    \label{A_{i,1}}
\end{lemma}

\begin{proof}
    A direct computation gives $A_{i,1}=\frac12\cos R\int_0^\pi G_i(v)\d v$. Since for both $j=i,i+1$ we have
    \[P_j(y_*\sin\theta)\leq \tau P(y_*\sin\theta)\leq\tau P(y_*)=\tau y_*,\]
    it follows that $A_{i,1}\leq\frac{\pi\tau}{2}\cos R\cot Ry_*=\frac{\pi\tau}{2}\cos^2 R$.
\end{proof}

Having rewritten the metrics at the two ends, for $u\in[0,1]$ we will apply linear interpolation to $Q_i$ and geometric interpolation to $A_i$, respectively, in order to construct the metrics on the intermediate layers. More rigorously, we define
\begin{align*}
    Q_{i,u} &= (1-u)Q_{i,0} + uQ_{i,1}, \\
    A_{i,u} &= (A_{i,0}(r))^{1-u} A_{i,1}^u, \\
    h_{i,u} &= A_{i,u} \left( \frac{\d\xi_i^2}{Q_{i,u}} + Q_{i,u} \d\psi^2 \right).
\end{align*}
Our neck metric $h_{\mathrm{neck},i}$ is defined by
\[
    h_{\mathrm{neck},i}\coloneqq \d t^2+h_{i,u(t)},\quad\text{where }u(t)\coloneqq\frac{1}{L}\log\left(1+\frac{\e^L-1}{T}t\right).
\]

Here $L>0$ is a constant, so that $u:[0,T]\to [0,1]$ is a monotonically increasing function with $u(0)=0,u(T)=1$. We now prove:

\begin{proposition}
    After fixing $R$, when the parameter $\tau$ of the core part is sufficiently small and the parameter $L$ of the neck is sufficiently large, we can always find $T>0$ and $0<r<R$ such that, on each connected component $B_R(p_i)\setminus\interior B_r(p_i)$ of the neck part, the metric $h_{\mathrm{neck},i}$ defined above has positive Ricci curvature, and on the two boundaries it satisfies, respectively,
    \[
        h_{\mathrm{neck},i}|_{\partial B_R(p_i)}=h_{i,1},\qquad h_{\mathrm{neck},i}|_{\partial B_r(p_i)}=h_{i,0}(r),
    \]
    as well as
    \[
        \begin{aligned}
            \II_{i,1}\coloneqq\II_{h_{\mathrm{neck},i}}|_{\partial B_R(p_i)}>h_{i,1},\qquad\II_{i,0}\coloneqq\II_{h_{\mathrm{neck},i}}|_{\partial B_r(p_i)}>-\frac{1}{2r}\,h_{i,0}(r).
        \end{aligned}
    \]
    \label{neck}
\end{proposition}

The restrictions of $h_{\mathrm{neck},i}$ to the two boundaries are clearly already the metrics we require, so below we only need to verify the Ricci curvature and the second fundamental form. We first look at the second fundamental form. Let $\II_i^t$ denote the second fundamental form of the sphere $\{t\}\times S^2$ in the neck (with $\partial_t$ as the unit outward normal vector). Using the basic properties of the connection and the commutativity of coordinate vector fields, we obtain
\[
    \II_{i}^t=\frac12\frac{\partial}{\partial t}h_{i,u(t)}.
\]

Now take the orthonormal tangent vectors $e_{\xi_i}=\sqrt{\frac{Q_{i,u(t_0)}}{A_{i,u(t_0)}}}\partial_{\xi_i}$ and $e_\psi=\frac{1}{\sqrt{A_{i,u(t_0)}Q_{i,u(t_0)}}}\partial_\psi$ on $\{t_0\}\times S^2$; we can then compute the principal curvatures in these two directions:
\[
    \begin{aligned}
        \kappa_{\xi_i}&=\II_{i}^{t_0}(e_{\xi_i},e_{\xi_i})\\
        &=\frac12\left.\frac{Q_{i,u(t_0)}}{A_{i,u(t_0)}}\frac{\partial}{\partial t}\left(\frac{A_{i,u(t)}}{Q_{i,u(t)}}\right)\right|_{t=t_0}\\
        &=\frac12\left.\frac{\partial}{\partial t}\log\frac{A_{i,u(t)}}{Q_{i,u(t)}}\right|_{t=t_0}\\
        &=\frac12\left[\partial_t\log A_{i,u(t)}-\partial_t\log Q_{i,u(t)}\right]_{t=t_0},
    \end{aligned}
\]
and
\[
    \begin{aligned}
        \kappa_\psi&=\II_{i}^{t_0}(e_\psi,e_\psi)\\
        &=\frac12\frac{1}{A_{i,u(t_0)}Q_{i,u(t_0)}}\left.\frac{\partial}{\partial t}(A_{i,u(t)}Q_{i,u(t)})\right|_{t=t_0}\\
        &=\frac12\left.\frac{\partial}{\partial t}\log(A_{i,u(t)}Q_{i,u(t)})\right|_{t=t_0}\\
        &=\frac12\left[\partial_t\log A_{i,u(t)}+\partial_t\log Q_{i,u(t)}\right]_{t=t_0}.
    \end{aligned}
\]

From the definitions of $A_{i,u}$ and $Q_{i,u}$ we know that
\[
    \partial_t\log A_{i,u(t)}=u'(t)c_i,\qquad \partial_t\log Q_{i,u(t)}(\xi_i)=u'(t)W_{i}(u(t),\xi_i),
\]
where $c_i=c_i(r)\coloneqq \log\frac{A_{i,1}}{A_{i,0}(r)},W_{i}(u,\xi_i)\coloneqq\frac{Q_{i,1}(\xi_i)-Q_{i,0}(\xi_i)}{Q_{i,u}(\xi_i)}$. In this notation, the two principal curvatures can be written concisely as
\begin{equation}
    \begin{gathered}
        \kappa_{\xi_i}=\kappa_{\xi_i}(t,\xi_i)=\frac{u'(t)}2\bigl(c_i-W_i(u(t),\xi_i)\bigr),\\
        \kappa_{\psi}=\kappa_\psi(t,\xi_i)=\frac{u'(t)}2\bigl(c_i+W_i(u(t),\xi_i)\bigr).
    \end{gathered}
    \label{principle}
\end{equation}

Since $\II_{i,1}=\II_i^T,\II_{i,0}=-\II_i^0$, we only need to estimate these two principal curvatures at $t=0$ and $t=T$ in order to obtain the estimates of the second fundamental form at the two ends. To this end, we first look at the following lemma:

\begin{lemma}
    For any $u\in[0,1]$, the limit $\lim\limits_{\xi_i\to\pm1}W_i(u,\xi_i)$ exists and equals $0$, and hence $W_i(u,\xi_i)$ can be extended to a continuous function on $[0,1]\times[-1,1]$.
    \label{Taylor}
\end{lemma}

\begin{proof}
    For $j\in\{0,1\}$, observe that $\xi_{i,j}=\pm1$ if and only if $\sin\theta_{i,j}=0$; substituting this into the definition of $Q_{i,j}$, we get
    $Q_{i,j}(\pm1)=0$, $Q'_{i,j}(-1)=\frac{2}{k_i},Q'_{i,j}(1)=-\frac{2}{k_{i+1}}$. Hence, using the Taylor expansion at $\xi_{i,j}=-1$, we have
    \[
        Q_{i,j}(\xi_i)=\frac{2}{k_i}(\xi_{i}+1)+O((\xi_{i}+1)^2),\qquad j=0,1.
    \]
    Thus $Q_{i,1}(\xi_i)-Q_{i,0}(\xi_i)=O((\xi_i+1)^2)$, while $Q_{i,u}(\xi_i)=\frac{2}{k_i}(\xi_i+1)+O((\xi_i+1)^2)$; therefore $\lim\limits_{\xi_i\to -1}W_i(u,\xi_i)=0$. The side $\xi_i\to1$ is treated in exactly the same way.
\end{proof}

\begin{lemma}
    Let $M_{Q,i}\coloneqq\max\limits_{u\in[0,1],\xi_i\in[-1,1]}|W_i(u,\xi_i)|$. Then $0\leq M_{Q,i}<\infty$, and when $T$ satisfies
    \begin{equation}
        \frac{r(\e^L-1)}{L}(c_i+M_{Q,i})
        < T <
        \frac{1-\e^{-L}}{2L}(c_i-M_{Q,i})
        \tag{II}
        \label{II}
    \end{equation}
    we have $\II_{i,1}>h_{i,1}$ and $\II_{i,0}>-\frac{1}{2r}h_{i,0}(r)$.
\end{lemma}

\begin{proof}
    We have $\II_{i,1}>h_{i,1}$ if and only if $\kappa_{\xi_i}(T,\xi_i)>1$ and $\kappa_\psi(T,\xi_i)>1$. Substituting \eqref{principle} and $u'(T)=\frac{1-\e^{-L}}{LT}$, we see that
    \[\II_{i,1}\geq \frac{1-\e^{-L}}{2LT}(c_i-M_{Q,i})h_{i,1},\]
    so that when $T<\frac{1-\e^{-L}}{2L}(c_i-M_{Q,i})$ we have $\II_{i,1}>h_{i,1}$; the other side is similar.
\end{proof}

Next we turn to the curvature part. We first make some preparations: let $K_t$ denote the Gaussian curvature on $\{t\}\times S^2$ determined by the metric $h_{i,u(t)}$, and let $e_t=\partial_t$, so that $\{e_t,e_{\xi_i},e_\psi\}$ is an orthonormal basis on the neck. A computation gives
\[K_t=-\frac{\partial^2_{\xi_i}Q_{i,u}}{2A_{i,u}}.\]
If we abbreviate $e_1=e_t,e_2=e_{\xi_i},e_3=e_\psi$, and let $\omega^i$ be the corresponding dual coframe, while $\Omega^j_i$ and $\theta^j_i$ denote the curvature $2$-forms and connection $1$-forms of the metric, respectively, then by the method of moving frames we can compute
\[
    \begin{gathered}
        \Omega_1^2=(\partial_t\kappa_{\xi_i}+\kappa_{\xi_i}^2)\omega^1\wedge\omega^2,\\
        \Omega_1^3=(\partial_t\kappa_{\psi}+\kappa_{\psi}^2)\omega^1\wedge\omega^3+\left[\frac{u'(t)\,\partial_{\xi_i}(Q_{i,1}-Q_{i,0})}{2\sqrt{A_{i,u(t)}Q_{i,u(t)}}}\right]\omega^2\wedge\omega^3,\\
        \Omega_2^3=\left[\frac{u'(t)\,\partial_{\xi_i}(Q_{i,1}-Q_{i,0})}{2\sqrt{A_{i,u(t)}Q_{i,u(t)}}}\right]\omega^1\wedge\omega^3+(\kappa_{\xi_i}\kappa_\psi-K_t)\omega^2\wedge\omega^3.
    \end{gathered}
\]
In particular, we obtain
\[
    \begin{gathered}
        \sec(e_t,e_{\xi_i})=-e_t\kappa_{\xi_i}-(\kappa_{\xi_i})^2,\\
        \sec(e_t,e_\psi)=-e_t\kappa_\psi-(\kappa_{\psi})^2,\\
        \sec(e_{\xi_i},e_{\psi})=K_t-\kappa_{\xi_i}\kappa_{\psi},
    \end{gathered}
\]
where the last formula can also be regarded as a consequence of the Gauss equation.

Now, using \eqref{principle}, we can compute $\Ric(e_t,e_t)=-c_iu''-\frac{(u')^2}{2}(c_i^2+W_i^2)$. Noting that $u$ in fact satisfies the equation $u''=-L(u')^2$ (this is also the entire motivation for our definition of $u$), we get
\begin{equation}
    \begin{aligned}
        \Ric(e_t,e_t)&=\frac{(u')^2}{2}[c_i(2L-c_i)-W_i^2]\\
        &\geq\frac{(u')^2}{2}[c_i(2L-c_i)-M_{Q,i}^2].
    \end{aligned}
    \tag{R1}
    \label{R1}
\end{equation}
The Ricci curvatures in the other two coordinate directions can be computed similarly: one only needs to note that $\partial_t W_i=-u'(t)W_i^2$ to get
\[
    \begin{aligned}
        \Ric(e_{\xi_i},e_{\xi_i})&=K_t+\frac{(u')^2}{2}\left[c_i(L-c_i)-(L-c_i)W_i-W_i^2\right],\\
        \Ric(e_\psi,e_\psi)&=K_t+\frac{(u')^2}{2}\left[c_i(L-c_i)+(L-c_i)W_i+W_i^2\right].
    \end{aligned}
\]

Thus the Ricci curvatures in these two directions both have the lower bound
\begin{equation}
    \Ric(e_{\xi_i},e_{\xi_i}),\ \Ric(e_\psi,e_\psi)\ge K_t+\frac{(u')^2}{2}\left[c_i(L-c_i)-|L-c_i|M_{Q,i}-M_{Q,i}^2\right].
    \tag{R2}
    \label{R2}
\end{equation}

A computation gives $\Ric(e_t,e_\psi)=\Ric(e_{\xi_i},e_\psi)=0$ (this can also be seen from the fact that $(t,\xi_i,\psi)\mapsto(t,\xi_i,-\psi)$ is an isometry of the neck). Therefore, if we have
\begin{equation}
    (\Ric(e_t,e_{\xi_i}))^2=\frac{[u'(t)\partial_{\xi_i}(Q_{i,1}-Q_{i,0})]^2}{4A_{i,u}Q_{i,u}}<\Ric(e_t,e_t)\Ric(e_{\xi_i},e_{\xi_i}),
    \tag{R3}
    \label{R3}
\end{equation}
then, together with $\Ric(e_t,e_t),\Ric(e_{\xi_i},e_{\xi_i}),\Ric(e_\psi,e_\psi)>0$, the positive Ricci curvature of the neck part is guaranteed.

\begin{lemma}
    For any $u\in[0,1]$, $\lim\limits_{\xi_i\to\pm1}\frac{[\partial_{\xi_i}(Q_{i,1}-Q_{i,0})]^2}{Q_{i,u}}=0$; hence, if we set $\widetilde{M}_{Q,i}=\max\limits_{\substack{u\in[0,1]\\\xi_i\in[-1,1]}}\frac{[\partial_{\xi_i}(Q_{i,1}-Q_{i,0})]^2}{Q_{i,u}}$, then $0\leq\widetilde{M}_{Q,i}<\infty$.
    \qed
\end{lemma}

\begin{proof}[Proof of Proposition \ref{neck}]
    We only need to prove that, for sufficiently small $\tau$ and sufficiently large $L$, we can find a pair of parameters $(r,T)$ such that \eqref{II}, \eqref{R1}, \eqref{R2} and \eqref{R3} above all hold (here, by saying that \eqref{R1} and \eqref{R2} hold we mean that the right-hand sides of the corresponding inequalities are positive). First, in order to deal with \eqref{R1}, we take $r=c\e^{-L}$, where $0<c<1/2$ is a positive constant to be given later. In this way $2L-c_i=\log\frac{c^2A_{i,0}(1)}{A_{i,1}}$ becomes a constant, which we denote by $\delta_i$. By Lemma \ref{A_{i,1}}, we can take $\tau$ sufficiently small so that $\delta_i>0$, and thus
    \[\eqref{R1}\geq \frac{(u')^2}{2}[2\delta_iL-\delta^2_i-M^2_{Q,i}]>0,\qquad L\to\infty.\]

    Now we take $T=(1+2c)/2$ and substitute $c_i=2L-\delta_i$ into \eqref{II}, which shows that
    \[
        \lim_{L\to\infty}\frac{r(\e^L-1)}{L}(c_i+M_{Q,i})=2c< T <1=\lim_{L\to\infty}\frac{1-\e^{-L}}{2L}(c_i-M_{Q,i}).
    \]
    Therefore \eqref{II} also holds in this case.

    Next we look at \eqref{R2}. We first estimate $K_t$:
    \begin{align}
        K_t&=\frac{(1-u)A_{i,0}(r)K_{0}+uA_{i,1}K_{T}}{A_{i,u}}\\
        &\geq\frac{(1-u)A_{i,0}(r)/r^2+(1+\kappa)uA_{i,1}}{A_{i,0}(r)^{1-u}A_{i,1}^{u}}\tag{\raisebox{-0.6ex}{*}}\label{*}\\
        &\geq r^{-2(1-u)}(1+\kappa)^u\tag{\raisebox{-0.6ex}{**}}\label{**}\\
        &=c^{-2(1-u)}\e^{2L(1-u)}(1+\kappa)^u.
    \end{align}
    Here in \eqref{*} we used the estimate $K_0\geq{1/r^2}$, which follows directly from O'Neill's formula \cite[Cor.~1]{ONeill1966} (alternatively, a direct computation gives $K_0=\frac1{r^2}\left(1+\frac{3k_i^2k_{i+1}^2}{F_i^4}\right)$), while \eqref{**} is the weighted arithmetic--geometric mean inequality. Now we take $c=\frac{1}{2\sqrt{1+\kappa}}$ and substitute it into the estimate of $K_t$, obtaining
    \[
        K_t\geq (1+\kappa)\e^{2L(1-u)}.
    \]
    Moreover, since
    \[
        c_i(L-c_i)-|L-c_i|M_{Q,i}-M_{Q,i}^2=-2L^2+O(L),
    \]
    combining this with $u'(t)=\frac{1-\e^{-L}}{LT}\e^{L(1-u)}$ and $T^2>4c^2=1/(1+\kappa)$, we obtain
    \[
        \eqref{R2}\geq \e^{2L(1-u)}\left[1+\kappa+\frac{(1-\e^{-L})^2}{T^2}\left(-1+O(1/L)\right)\right]>0,\qquad L\to\infty.
    \]

    Finally we deal with \eqref{R3}. In fact, we only need to prove
    \[
        \frac{\widetilde M_{Q,i}}{4A_{i,u}}<[\delta_iL+O(1)]\e^{2L(1-u)}\left[1+\kappa+\frac{(1-\e^{-L})^2}{T^2}\left(-1+O(1/L)\right)\right].
    \]

    Since $A_{i,u}\e^{2L(1-u)}=A_{i,1}\e^{\delta_i(1-u)}\geq A_{i,1}>0$, the inequality to be proved clearly holds as $L\to\infty$.
\end{proof}

Finally, gluing the metric on the core part and the metric on the neck part, we obtain the desired metric on $S^3\setminus\bigcup(\interior B_r(p_i))$:

\begin{proposition}
    For sufficiently small $r>0$, there exists on $S^3\setminus\bigcup(\interior B_r(p_i))$ a $T^2/K$-invariant quotient metric $h$ satisfying the boundary condition $h|_{\partial B_r(p_i)}=h_{i,0}(r)$, such that $\pi_K^*h$ can be smoothly extended to a symmetric $(0,2)$-tensor on $M\setminus\interior D$, and such that, for the slice $S$ in Lemma \ref{angle}, $\pi_K^*h|_S$ is a Riemannian metric of positive Ricci curvature on $S$.
    \label{quotient}
\end{proposition}

\begin{proof}
    It is easy to verify that the actions of $T^2/K$ on the core and on the neck are, respectively, $(\rho,s,\psi)\mapsto(\rho,s,\psi+\alpha)$ and $(t,\xi_i,\psi)\mapsto (t,\xi_i,\psi+\alpha)$; hence $h_{\mathrm{core}}$ and $h_{\mathrm{neck},i}$ are both $T^2/K$-invariant. In the construction of $h_{\mathrm{core}}$ we have already required $\pi_K^*h_{\mathrm{core}}$ to be smooth; we now show that $\pi_K^*h_{\mathrm{neck},i}$ is smooth as well.

    Since $\xi_i+1$ is proportional to the area of the spherical cap starting from the pole, we may set $\xi_i=-1+\varrho^2$, where, near the pole, $\varrho$ approximately represents the length of the meridian starting from the pole. Since $\d\xi_i=2\varrho \d\varrho$, combining this with the estimates in Lemma \ref{Taylor}, we obtain
    \[Q_{i,u}(-1+\varrho^2)=\frac{2}{k_i}\varrho^2\mathcal{R}_i(t,\varrho^2),\]
    where $\mathcal R_i$ is a smooth function satisfying $\mathcal{R}_i(t,0)=1$. Hence, using Lemma \ref{angle} once more, we obtain
    \begin{equation}
        \pi_K^*h_{\mathrm{neck},i}=\d t^2+2k_iA_{i,u}\left(\frac{\d\varrho^2}{\mathcal{R}_i}+\varrho^2\mathcal{R}_i\d\phi^2\right).
        \label{back}
    \end{equation}

    Now let $X=\varrho\cos\phi,Y=\varrho\sin\phi$, so that $X\d X+Y\d Y=\varrho \d\varrho$ and $\d X^2+\d Y^2=\d\varrho^2+\varrho^2\d\phi^2$. Then the expression inside the parentheses in \eqref{back} becomes
    \[
        -\frac{\mathcal{R}_i+1}{\mathcal{R}_i}\frac{\mathcal{R}_i-1}{\varrho^2}(X\d X+Y\d Y)^2+\mathcal{R}_i(\d X^2+\d Y^2).
    \]
    For any $t$, the limit $\lim_{\varrho\to0}\frac{\mathcal{R}_i(t,\varrho^2)-1}{\varrho^2}=\partial_2\mathcal{R}_i(t,0)$ exists and is smooth, and therefore $\pi_K^*h_{\mathrm{neck},i}$ is indeed smooth.

    Now we smoothly glue $h_{\mathrm{core}}$ and $h_{\mathrm{neck},i}$, and prove that the glued metric is still $T^2/K$-invariant and is smooth after being pulled back by $\pi_K$. To this end, using the normal exponential maps of $h_{\mathrm{core}}$ and $h_{\mathrm{neck},i}$ respectively, we introduce a signed distance coordinate $v$ on the two sides of $\partial B_R(p_i)$, with the convention that $v\geq0$ on the core side and $v\leq0$ on the neck side. We can then rewrite the metrics on the core side and on the neck side, respectively, as
    \[
        \begin{aligned}
            h_{\mathrm{core}}=\d v^2+q_+(v),\\
            h_{\mathrm{neck},i}=\d v^2+q_-(v).
        \end{aligned}
    \]
    Here $q_+(v)$ and $q_-(v)$ are both Riemannian metrics defined on $\partial B_R(p_i)$ and depending on $v$, with $q_-(0)=q_+(0)$ and $\II_{h_{\mathrm{core}}}+\II_{i,1}=\frac{1}{2}(q_-'(0)-q_+'(0))>0$. Perelman's idea is that, near $\partial B_R(p_i)$, we can find a family of smooth metrics $q(v)$ such that, for some very small $\delta>0$, we have
    \[
        q(v)=
        \begin{cases}
            q_+(v),\qquad v\geq \delta, \\
            q_-(v),\qquad v\leq -\delta.
        \end{cases}
    \]
    Moreover, using the fact that $q'_-(0)-q_+'(0)>0$, we can choose such a $q(v)$ so that $\d v^2+q(v)$ still has positive Ricci curvature. To this end, he briefly described the construction of the above gluing in \cite[\S~4]{Perelman1997}. However, in our situation we also need to verify that the glued metric is still $T^2/K$-invariant and is smooth after being pulled back by $\pi_K$. For this purpose, We follow the proofs of Perelman's gluing theorem given by Botvinnik, Walsh and Wraith \cite{BotvinnikWalshWraith2019} and its generalization by Reiser and Wraith \cite{ReiserWraith2026} to examine the above gluing process further.

    We first examine how to perform the gluing so that the metric remains $T^2/K$-invariant. First, \cite[\S~2.2, Thm.~2]{BotvinnikWalshWraith2019} use cubic polynomial interpolation in $v$ to construct a family of metrics $q_{1}(v)$ on $\partial B_R(p_i)$ that depends on $v$ in a $C^1$ manner. Their computation shows that, when $\delta$ is sufficiently small, $\d v^2+q_{1}(v)$ still has positive Ricci curvature except at the singlar point $v=\pm\delta$. Subsequently, \cite[Thm.~A(i)]{ReiserWraith2026} further point out in their paper that, for such a $C^1$-smooth metric, we can successively apply convolution and smooth cutoff in $v$ to mollify $q_{1}(v)$ into a metric $q(v)$ depending smoothly on $v$, while still preserving the positive Ricci curvature of $\d v^2+q(v)$. Since polynomial interpolation, convolution, and cutoff all commute with the group action, the glued metric constructed in this way is indeed $T^2/K$-invariant.

    Finally, we set out to verify that $h\coloneqq \d v^2+q(v)$ is still smooth after being pulled back by $\pi_K$. We adopt the notation of Lemma \ref{angle}, and write $\Sigma\coloneqq S\cap \pi_K^{-1}(\partial B_R(p_i))$ and $\pi_\Sigma\coloneqq \pi_K|_\Sigma$. Since the local expression of $\pi_K$ is independent of $\tau$, it is sufficient to show that $\pi_K^*h|_S$ is smooth. Note that where $\rho\neq0$, $\pi_K|_S$ is in fact a local isometry; using the naturality of the exponential map, we obtain that for $\widetilde{p}\in\pi_\Sigma^{-1}(p)$ we have $\pi_K(\widetilde{p},v)=(p,v)$. It follows that, if we write $\pi_K^{*}h_{\mathrm{core}}|_S$ and $\pi_K^{*}h_{\mathrm{neck},i}|_S$ as $\d v^2+\widetilde{q}_+(v)$ and $\d v^2+\widetilde{q}_-(v)$ respectively, then we have
    \[\widetilde{q}_{\pm}(v)=\pi_\Sigma^*q_{\pm}(v).\]
    We have already proved that $\pi_K^{*}h_{\mathrm{core}}$ and $\pi_K^{*}h_{\mathrm{neck},i}$ are both smooth, and therefore $\widetilde{q}_{\pm}(v)$ are smooth as well. In the construction above from $q_{\pm}(v)$ to $q(v)$, $\pi_\Sigma^*$ commutes with every step; hence $\pi_\Sigma^*q(v)$ is also smooth. In this way we have proved the smoothness of $\pi_K^*h|_S=\d v^2+\pi_\Sigma^*q(v)$, and it can be smoothly extended to $\rho=0$. Next, we lift the normal coordinates on the two sides equivariantly to dimension four, and use them to determine the smooth structure after gluing. Combining this with the uniqueness of the smooth structure after gluing from \cite[Thm.~9.4]{Kankaanrinta2007}\footnote{Although Theorem 9.4 is stated for manifolds without boundary, we may apply it to the interior $M\setminus D$, equipped with the original and the glued smooth structures, respectively. The resulting equivariant diffeomorphism can be chosen to be the identity outside a sufficiently small invariant neighborhood $U$ of the gluing hypersurface, with $\overline U\subset M\setminus D$. It therefore extends smoothly by the identity to $M\setminus\operatorname{int}D$.}, we pull the above smooth tensor back to the original manifold via an equivariant diffeomorphism, and still denote it by $\pi_K^*h$.
\end{proof}

\section{Construction of the metric on \texorpdfstring{$M\setminus\interior D$}{M ∖ int(D)}}

In what follows we still denote by $V$ the vector field generated by $K$. In this section we will use the metric $h$ from Proposition \ref{quotient} to construct the metric $g_{\mathrm{ext}}$ on $M\setminus\interior D$. However, just as in the earlier construction of the neck, we need to prescribe in advance the metric of $g_{\mathrm{ext}}$ on the boundary to be
\[
    g_{\mathrm{ext}}|_{\partial D_i}\coloneqq g_{i,\ep}|_{\partial D_i},\qquad g_{i,\ep}\coloneqq g_E-\frac{g_E(V,\cdot)g_E(V,\cdot)}{\ep^2+g_E(V,V)},
\]
where $0<\ep<1$ is a sufficiently small constant and $g_E$ is the Euclidean metric on $D_i$, so that $g_{i,\ep}$ is a metric defined on $D_i$.

\begin{lemma}
    The metric $g_{i,\ep}$ is a well-defined $T^2$-invariant metric, and therefore its restriction to the boundary, $g_{i,\ep}|_{\partial D_i}$, is also a well-defined $T^2$-invariant metric. Furthermore, the quotient metric of $g_{i,\ep}|_{\partial D_i}$ under $\pi_K$ is the same as the quotient metric of $g_E|_{\partial D_i}$ under $\pi_K$ (both are $h_{i,0}(r)$), and hence it agrees with the boundary condition that we imposed in the neck part.
    \label{11}
\end{lemma}

\begin{proof}
    For any $X\in TD_i$, the Cauchy--Schwarz inequality gives
    \[g_{i,\ep}(X,X)\geq\frac{\ep^2}{\ep^2+g_E(V,V)}g_E(X,X)\geq0,\]
    which shows that $g_{i,\ep}$ is well defined as a metric; moreover, the $T^2$-invariance of $g_{i,\ep}$ follows from the $T^2$-invariance of $g_E$ and the commutativity of $T^2$. Finally, from $g_{i,\ep}(V,X)=\frac{\ep^2}{\ep^2+g_E(V,V)}g_E(V,X)$ we see that $g_{i,\ep}$ and $g_E$ have the same quotient metric under $\pi_K$.
\end{proof}

In order to construct $g_{\mathrm{ext}}$, we first use averaging over $T^2$ and smooth cutoff functions to construct an auxiliary metric $g_0$ on $M\setminus\interior D$ (it need not have positive Ricci curvature) such that $T^2$ acts isometrically with respect to $g_0$ and $g_0|_{\partial D}=g_E|_{\partial D}$. Using $g_0$, we define the $1$-form
\[\eta(X)\coloneqq\frac{g_0(V,X)}{g_0(V,V)}.\]
Clearly $\eta(V)=1$, and $X\in\ker\eta$ if and only if $g_0(X,V)=0$. Moreover, using the commutativity of $T^2$, it is easy to show that $\eta$ is $T^2$-invariant.

We wish to construct a smooth positive function $l$ defined on $M\setminus\interior D$, and we require that $l(\tau(p))=l(p)$ for any $p\in M\setminus\interior D,\tau\in T^2$, together with the boundary condition $l|_{\partial D}=\frac{\ep|V|_{g_E}}{\sqrt{\ep^2+|V|^2_{g_E}}}$. From this we obtain the following metric on $M\setminus\interior D$:
\[g_{\mathrm{ext}}=\pi_K^*h+l^2\eta^2.\]

\begin{lemma}
    The metric $g_{\mathrm{ext}}$ defined in this way is $T^2$-invariant, and it indeed satisfies the boundary condition $g_{\mathrm{ext}}|_{\partial D_i}=g_{i,\ep}|_{\partial D_i}$.
    \label{invariant}
\end{lemma}

\begin{proof}
    The $T^2$-invariance of $g_{\mathrm{ext}}$ follows immediately from the $T^2/K$-invariance of $h$ and the $T^2$-invariance of $l$ and $\eta$.
    On the other hand, when restricted to $\partial D$, a direct computation shows that $g_{\mathrm{ext}}(V,V)=l^2=g_{i,\ep}(V,V)$; combined with Lemma \ref{11}, this gives $g_{\mathrm{ext}}|_{\partial D_i}=g_{i,\ep}|_{\partial D_i}$.
\end{proof}

We now set out to construct $l$, and require that the metric $g_{\mathrm{ext}}$ defined from it have positive Ricci curvature. First, we compute the curvature of $M\setminus\interior D$ with respect to the metric $g_{\mathrm{ext}}$.

Let $i,j,k,m\in\{1,2,3\}$. In what follows, in order to distinguish the notation, we adopt the convention that symbols with an overline correspond to the quotient space $(M\setminus\interior D)/K$, while symbols without an overline correspond to $M\setminus\interior D$. For example, we take $p\in M\setminus\interior D$ and write $q=\pi_K(p)$. In a neighborhood of $q$, we choose a local smooth orthonormal frame $\{\bar e_1,\bar e_2,\bar e_3\}$ with respect to $h$ such that $\nabla^h_{\bar e_i}\bar e_j(q)=0$, and let $e_i$ be the horizontal lift of $\bar e_i$ (that is, $e_i\in\ker\eta$ and $\d\pi_K(e_i)=\bar e_i$). Then $\{e_1,e_2,e_3,e_4\coloneqq V/l\}$ is an orthonormal frame on $M\setminus\interior D$, and if we denote by $\{\omega^1,\omega^2,\omega^3,\omega^4\}$ the corresponding dual coframe, then $\omega^i=\pi_K^*\bar\omega^i$ and $\omega^4=l\eta$, so that $g_{\mathrm{ext}}$ can be written as $g_{\mathrm{ext}}=(\omega^1)^2+(\omega^2)^2+(\omega^3)^2+(\omega^4)^2$. In addition, we have $\d\eta=\frac{1}{2}F_{ij}\omega^i\wedge\omega^j$, where $F_{ij}\coloneqq \d\eta(e_i,e_j)$. Note that, according to our index convention, the summation indices above do not include $4$; that is, the expansion of $\d\eta$ contains no terms involving $\omega^i\wedge\omega^4$.

Now, using the method of moving frames, we can compute (all of the following are results computed at a single point):
\[
    \begin{aligned}
        \Omega_i^4&= \left(\frac{l_{ij}}{l}-\frac{l^2}{4}\sum_{k=1}^{3}F_{kj}F_{ki}\right)\omega^j\wedge\omega^4\\
        &\quad+\frac12\left(l_iF_{jk}-l_kF_{ij}-l e_k(F_{ij})\right)\omega^j\wedge\omega^k,\\[1em]
        \Omega_i^j&= \pi_K^*\bar\Omega_i^j\\
        &\quad+\frac12\left(2l_kF_{ij}+l e_k(F_{ij})+l_jF_{ik}-l_iF_{jk}\right)\omega^k\wedge\omega^4\\
        &\quad+\frac{l^2}{4}\left(F_{ij}F_{km}-F_{jk}F_{im}\right)\omega^k\wedge\omega^m.
    \end{aligned}
\]

Here $l_i\coloneqq e_i(l)$ and $l_{ij}\coloneqq e_je_i(l)$. Note that $l$ is $K$-invariant, so $l$ induces a function $\bar l$ on $(M\setminus\interior D)/K$ satisfying $l=\bar l\circ\pi_K$. Therefore,
using our earlier assumption that $\nabla^h_{\bar e_i}\bar e_j(q)=0$ at the point $\pi_K(p)=q$, we have $l_{ij}=(\Hess_h\bar l)_{ij}\circ\pi_K$ and whence we can simplify the Ricci curvature on $M\setminus\interior D$ to
\[
    \begin{aligned}
        \Ric(e_4,e_4)&=\frac{l^2}{4}\sum_{i,j=1}^3 F_{ij}^2-\frac{(\Delta_h \bar l)\circ\pi_K}{l},\\
        \Ric(e_i,e_4)&=\frac{1}{2}\sum_{j=1}^3(3l_jF_{ij}+le_j(F_{ij})),\\
        \Ric(e_i,e_j)&=\Ric_h(\bar e_i,\bar e_j)\circ\pi_K+\frac{l^2}{2}\sum_{k=1}^3F_{ik}F_{kj}-\frac{(\Hess_h \bar l)_{ij}\circ\pi_K}{l}.
    \end{aligned}
\]

Using the basic connection properties of Riemannian submersions and the fact that unit Killing vector fields generate geodesics, we have the following observation:
\begin{lemma}
    Let $f$ be a smooth $T^2$-invariant function defined on $M\setminus\interior D$, and let $\bar f$ be the function defined on $(M\setminus\interior D)/K$ satisfying $f=\bar f \circ\pi_K$. If we now introduce on $M\setminus\interior D$ the metric
    \[g_*=\pi_K^*h+\eta^2,\]
    then we have:

    \label{trans}
    \begin{enumerate}[label=(\roman*), leftmargin=*, nosep]
        \item $(\Hess_{g_*}f)(e_i,e_j)=((\Hess_h\bar f)(\bar e_i,\bar e_j))\circ\pi_K$.

        \item $\Delta_{g_*}f=(\Delta_h\bar f)\circ\pi_K$.
    \end{enumerate}
    \qed
\end{lemma}

From now on we write $f=|V|_{g_0}$. The core ingredient in our construction of $l$ is $m^{0}_\ep\coloneqq(1+\ep^2f^{-2})^{-1/2}$, which comes from the boundary condition of $l$. We first make some simple estimates on $m^{0}_\ep$:

\begin{lemma}
    When $\ep$ is sufficiently small, $1/2\leq m^{0}_\ep\leq1$, and its first two derivatives satisfy the estimates
    \[
        \begin{aligned}
            |m_\ep^{0}-1|&\lesssim \ep^2,\\
            |\d m_\ep^{0}|_{g_*}&\lesssim \ep^2,\\
            |\Hess_{g_*}m_\ep^{0}|_{g_*}&\lesssim \ep^2.
        \end{aligned}
    \]
    \label{estimate}
\end{lemma}

\begin{proof}
    Taking the Taylor expansion of $m^0_\ep$ with respect to $\ep$ gives $m^0_\ep=1-\frac12 \frac{\ep^2}{f^2}+o(\ep^2)=1+O(\ep^2)$, which proves the first estimate. By the chain rule we get $\d m^0_\ep=-\frac{\ep^2}{2}(1+\ep^2f^{-2})^{-3/2}\d(f^{-2})$; since $|\d(f^{-2})|_{g_*}$ is a continuous function on the compact set $M\setminus\interior D$, it is bounded, and $(1+\ep^2f^{-2})^{-3/2}\leq1$, so the second estimate is also proved. Finally we look at the third estimate: a direct computation gives $\Hess_{g_*}m^0_\ep=\frac{\ep^2}{(\ep^2+f^2)^{3/2}}\Hess_{g_*}f-\frac{3\ep^2f}{(\ep^2+f^2)^{5/2}}(\d f)^2$; since $f,e_i(f),\Hess_{g_*}f(e_i,e_j)$ and $|\d f|^2_{g_*}$ all have bounds independent of $\ep$, the last estimate is proved as well.
\end{proof}

The other ingredient in our construction of $l$ is the function $\Phi\in C^{\infty}(M\setminus\interior D)$ given by the following standard result from elliptic equation theory (see \cite[Ch.~5, \S\S~1--2]{Taylor2011}):

\begin{lemma}
    Consider the partial differential equation
    \begin{equation}
        \begin{cases}
            \Delta_{g_*}\Phi=-1 \\
            \Phi|_{\partial D}=0
        \end{cases}.
        \label{pde}
    \end{equation}
    Then the solution of \eqref{pde} uniquely defines a $T^2$-invariant smooth function $\Phi$ on $M\setminus\interior D$, and $\Phi(p)>0$ when $p\in M\setminus D$.
\end{lemma}

We now define
\[l=l_\ep\coloneqq\ep m_\ep,\qquad m_\ep\coloneqq m^0_\ep+\ep^{3/2}\Phi,\]
and we will prove:
\begin{proposition}
    The metric $g_{\mathrm{ext}}$ defined by the above $l_\ep$ satisfies the boundary condition $g_{\mathrm{ext}}|_{\partial D_i}=g_{i,\ep}|_{\partial D_i}$, and when $\ep$ is sufficiently small this metric has positive Ricci curvature.
\end{proposition}

\begin{proof}
    It is easy to verify that $g_{\mathrm{ext}}$ is well defined and satisfies the boundary condition. Combining the results of the computation of the Ricci curvature with Lemma \ref{trans}, we obtain
    \begin{equation}
        \begin{aligned}
            \Ric(e_4,e_4)&\geq-\frac{\Delta_{g_*}l_\ep}{l_\ep}\\
            &=-\frac{\Delta_{g_*}m^0_\ep+\ep^{3/2}\Delta_{g_*}\Phi}{m_\ep}\\
            &\geq\frac{1}{m_\ep}\ep^{3/2}(1-C_1\ep^{1/2})\\
            &\geq C_2\ep^{3/2},\qquad \ep\to0,
        \end{aligned}
        \label{44}
    \end{equation}
    where the second-to-last line uses the fact that $\Delta_{g_*}m^0_\ep\leq C_1\ep^2$ holds for some constant $C_1>0$, which follows directly from our earlier estimate on $\Hess_{g_*}$. The last line holds because $m_\ep$ has the upper bound $1+\max \Phi$ and because $1-C_1\ep^{1/2}\geq 1/2$ when $\ep$ is sufficiently small; these two facts give $C_2\coloneqq 1/(2+2\max \Phi)$. By Lemma \ref{estimate} we know that $l_\ep=\ep+O(\ep^{5/2})$ and $|(l_\ep)_j|\lesssim \ep^{5/2}$; in addition, $F_{ij}$ and $e_j(F_{ij})$ are also bounded. Therefore there exists $C_3>0$ such that
    \begin{equation}
        |\Ric(e_i,e_4)|\leq C_3\ep.
        \label{i4}
    \end{equation}
    Moreover, using $m_\ep\geq m_\ep^0\geq 1/2$, we see that there exists $C_4>0$ such that
    \begin{equation}
        \begin{aligned}
            |\Ric(e_i,e_j)-\Ric_h(\bar e_i,\bar e_j)\circ\pi_K|&\leq\frac{l_\ep^2}{2}\left|\sum_{k=1}^3F_{ik}F_{kj}\right|+\left|\frac{\Hess_{g_*}m_\ep}{m_\ep}\right|\\
            &\leq C_4\ep^2+2|\Hess_{g_*}m^0_\ep|+2\ep^{3/2}|\Hess_{g_*}\Phi|\\
            &\lesssim \ep^{3/2}.
        \end{aligned}
        \label{near}
    \end{equation}
    We already know that $\Ric_h$ is a continuous positive definite matrix on the compact set $(M\setminus\interior D)/K$\footnote{Near $C$, consider the slice $S$ in Lemma \ref{angle}: by Proposition \ref{quotient}, $\pi_K^*h|_S$ is a smooth metric of positive Ricci curvature, so on a sufficiently small relatively compact neighborhood its Ricci curvature has a uniform positive lower bound. Noting further that $\pi_K|_S$ is a local isometry where $\rho\neq0$, we see that the corresponding lower bound also applies to the regular part of the quotient space.}, so there exists $\mu>0$ such that $\Ric_h\geq \mu h$. Therefore, using the continuity of matrices and \eqref{near}, we see that when $\ep$ is sufficiently small we have the matrix inequality
    \begin{equation}
        \begin{aligned}
            \Ric(e_i,e_j)\geq \frac{\mu}{2}\delta_{ij}.
        \end{aligned}
        \label{ij}
    \end{equation}
    Finally, we can always choose $\ep$ small enough that $\frac{\mu}{2}C_2\ep^{3/2}>3(C_3\ep)^2$; combining this with \eqref{44}, \eqref{i4} and \eqref{ij} then completes the proof of the curvature part.
\end{proof}

We now turn to the second fundamental form. Unless explicitly stated otherwise, all the computations below are carried out with respect to $g_{\mathrm{ext}}$.

Next we choose anew a local orthonormal frame $\bar e_1,\bar e_2,\bar e_3$ on $(M\setminus\interior D)/K$, and require that $\bar e_1=-e_t$ (see the construction of the neck part), so that on the boundary $\bar e_1$ becomes the unit outward normal vector. Take the horizontal lifts of $\bar e_1,\bar e_2,\bar e_3$, and still write $e_4=V/l$; then $\{e_1,e_2,e_3,e_4\}$ is an orthonormal basis on $M\setminus\interior D$, and by the basic properties of Riemannian submersions and the definition of $V$ we see that $e_1$ is the unit outward normal vector on $\partial D$, while $e_2,e_3,e_4$ are all tangent to $\partial D$.

\begin{proposition}
    There exists a constant $C_{\mathrm{ext}}>0$ independent of $\ep$ such that the second fundamental form on $M\setminus\interior D$ satisfies the following estimate:
    \[\II_{\mathrm{ext}}\geq-\frac{1}{r}\pi_K^*h_{i,0}(r)-C_{\mathrm{ext}}\ep^{3/2}g_{i,\ep}|_{\partial D_i}.\]
    \label{final1}
\end{proposition}

\begin{proof}
    We prove the corresponding matrix inequality in the basis $\{e_2,e_3,e_4\}$. From $\II_{\mathrm{ext}}(e_a,e_b)=g_{\mathrm{ext}}(\nabla_{e_a}e_1,e_b)=\theta_1^b(e_a)$, we obtain that the expressions of the above three tensors in this basis are
    \[
        \II_{\mathrm{ext}}=
        \left(
        \begin{array}{ccc}
            \multicolumn{2}{c}{\raisebox{-1em}{$\II_{i,0}\circ\pi_K$}} & \frac{l}{2}F_{12} \\
            \multicolumn{2}{c}{} & \frac{l}{2}F_{13} \\
            \frac{l}{2}F_{12} & \frac{l}{2}F_{13} & \frac{l_1}{l}
        \end{array}
        \right),
        \qquad
        \pi_K^*h_{i,0}(r)=
        \begin{pmatrix}
            1 & & \\
            & 1 & \\
            & & 0
        \end{pmatrix},
        \qquad
        g_{i,\ep}=I_3\coloneqq
        \begin{pmatrix}
            1 & & \\
            & 1 & \\
            & & 1
        \end{pmatrix}.
    \]
    Combining this with the estimates from Proposition \ref{neck} and Lemma \ref{estimate}, namely $\II_{i,0}\geq -\frac1{2r}h_{i,0}(r)$ as well as $\frac{l}2 F_{12}=O(\ep)$ and $l_1/l=O(\ep^{3/2})$, we obtain
    \[
        \begin{aligned}
            \II_{\mathrm{ext}}+\frac{1}{r}\pi_K^*h_{i,0}(r)&\geq
            \left(
            \begin{array}{ccc}
                \multicolumn{2}{c}{\raisebox{-1em}{$\dfrac{1}{2r}I_2$}} & \frac{l}{2}F_{12} \\
                \multicolumn{2}{c}{} & \frac{l}{2}F_{13} \\
                \frac{l}{2}F_{12} & \frac{l}{2}F_{13} & \frac{l_1}{l}
            \end{array}
            \right)\\
            &\geq
            \diag{0,0,\frac{l_1}{l}-\frac{rl^2}{2}(F_{12}^2+F_{13}^2)}\\
            &\gtrsim \diag{0,0,-\ep^{3/2}}\\
            &\gtrsim-\ep^{3/2}I_3.
        \end{aligned}
    \]

    Here the second inequality uses a simple fact about matrices: for a positive definite symmetric matrix $A$ and a symmetric matrix $D$, we have
    \[
        \begin{pmatrix}
            A & B \\
            B^T & D
        \end{pmatrix}
        \geq
        \begin{pmatrix}
            0 & 0 \\
            0 & D-B^TA^{-1}B
        \end{pmatrix}.
    \]
    It follows immediately from
    \[
        \begin{pmatrix}
            A & B \\
            B^T & B^TA^{-1}B
        \end{pmatrix}
        =
        \begin{pmatrix}
            I \\
            B^TA^{-1}
        \end{pmatrix}
        A
        \begin{pmatrix}
            I & A^{-1}B
        \end{pmatrix}
        \geq0.
    \]
\end{proof}

\section{Construction of the metric on the four-dimensional balls}

In this section we will construct the metric $g_{D_i}$ on $D_i$, and at the end glue it smoothly with $g_{\mathrm{ext}}$ to obtain the target metric on $M$. At the very beginning of the previous section we defined an auxiliary metric $g_{i,\ep}$ on $D_i$; its construction in fact comes from the Cheeger deformation \cite{Cheeger1973}, \cite[\S~1, Prop.~1.1]{Ziller2009}, as we will explain in detail in the first lemma of this section. The metric $g_{D_i}$ that we eventually construct is in fact obtained by applying a conformal change to $g_{i,\ep}$. To this end, we first study some basic properties of $g_{i,\ep}$, then use the transformation formulas for the Ricci curvature and the second fundamental form under conformal changes to find the motivation for the construction of the conformal factor $u_{i,\ep}$, and finally verify that the metric $g_{D_i}$ constructed in this way indeed satisfies all the requirements.

\begin{lemma}
    Equip $D_i\times S^1$ with the metric $g_{\ep}\coloneqq g_E+\ep^2\d\vartheta^2$. Then $g_{i,\ep}$ is the quotient metric on $(D_i\times S^1)/S^1\cong D_i$, where $S^1$ acts on $D_i\times S^1$ by the diagonal action. More precisely, consider the action of $S^1$ on $D_i\times S^1$
    \[
        \e^{it}(z,\vartheta)\coloneqq (\e^{it}z,t+\vartheta),\quad \e^{it}\in S^1,\;z\in D_i,\;\vartheta\in S^1,
    \]
    where the action of $S^1$ on $D_i$ is defined to be the action of $K$ on $D_i$; see Lemma \ref{conner} and the part preceding Lemma \ref{7}. Via the natural diffeomorphism $(D_i\times S^1)/S^1\cong D_i\times\{0\}\cong D_i$, the resulting quotient map
    \[\pi_i:(D_i\times S^1,g_\ep)\to(D_i,g_{i,\ep})\]
    is a Riemannian submersion.
\end{lemma}

\begin{proof}
    Since the vector field generated by $K$ on $D_i$ is $V$, the vector field generated by $S^1$ on $D_i\times S^1$ is $\widehat{V}\coloneqq (V,\partial_{\vartheta})$. For any tangent vector $X$ of the base space $D_i$, its horizontal lift to $D_i\times S^1$ (that is, the part of the lift perpendicular to $\widehat{V}$) is
    \[
        \begin{aligned}
            \widetilde X&=(X,0)-\frac{g_\ep((X,0),(V,\partial_\vartheta))}{g_\ep((V,\partial_\vartheta),(V,\partial_\vartheta))}(V,\partial_\vartheta)\\
            &=(X,0)-\frac{g_E(X,V)}{\ep^2+|V|^2_{g_E}}(V,\partial_\vartheta)\\
            &=\left(X-\frac{g_E(X,V)}{\ep^2+|V|^2_{g_E}}V,-\frac{g_E(X,V)}{\ep^2+|V|^2_{g_E}}\partial_\vartheta\right),
        \end{aligned}
    \]
    and a direct computation then gives
    \[
        \begin{aligned}
            g_\ep(\widetilde X,\widetilde X)&=|X|^2_{g_E}-2\frac{g_E(X,V)}{\ep^2+|V|^2_{g_E}}g_E(X,V)+\left[\frac{g_E(X,V)}{\ep^2+|V|^2_{g_E}}\right]^2|V|^2_{g_E}+\ep^2\left[\frac{g_E(X,V)}{\ep^2+|V|^2_{g_E}}\right]^2\\
            &=|X|^2_{g_E}-\frac{g_E(X,V)g_E(X,V)}{\ep^2+|V|^2_{g_E}}\\
            &=g_{i,\ep}(X,X).
        \end{aligned}
    \]
\end{proof}

Using this lemma, we can compute fairly easily the Ricci curvature of $(D_i,g_{i,\ep})$ and the second fundamental form of the boundary $\partial D_i$. The tools we use here are classical results on Riemannian submersions, in particular O'Neill's formula \cite[Cor.~1]{ONeill1966}. In what follows, unless otherwise specified, the matrix form of every $(0,2)$-tensor is understood to be its representation in the orthonormal basis $\{e_1=z_i/r_i,e_2,e_3,e_4=V/|V|_{g_{i,\ep}}\}$.

\begin{lemma}
    Let $\lambda_i=\min\{|a_i|,|b_i|\}>0$,
    where $a_i,b_i$ are defined by $w=a_iv_i+b_iv_{i+1}$ (see Lemma \ref{conner} and the part preceding Lemma \ref{7}). Then we have
    \[
        \Ric_{g_{i,\ep}}\geq\frac{3\lambda_i^2}{(\ep^2+|V|_{g_E}^2)^2}
        \diag{\ep^2,\ep^2+|V|_{g_E}^2,\ep^2+|V|_{g_E}^2,\ep^2}.
    \]
    \label{Riciep}
\end{lemma}

\begin{proof}
    Define
    \[
        \begin{aligned}
            J_i:\C\times \C&\longrightarrow \C\times \C\\
            (z_{i,1},z_{i,2})&\mapsto(\sqrt{-1}a_iz_{i,1},\sqrt{-1}b_iz_{i,2}).
        \end{aligned}
    \]
    Since the action of $K$ on $D_i$ can be expressed as $[tw](z_{i,1},z_{i,2})=(\e^{\sqrt{-1}a_it}z_{i,1},\e^{\sqrt{-1}b_it}z_{i,2})$, differentiating both sides of this identity at $t=0$ shows that, in the local coordinates $z_i=(z_{i,1},z_{i,2})\in D_i$, the vector field $V$ can be expressed as $V(z_i)=J_i(z_{i,1},z_{i,2})$. In addition, our choice of $w$ immediately tells us that $\lambda_i>0$.

    Next take orthonormal tangent vectors $X,Y$ in $(D_i,g_{i,\ep})$, and abbreviate their horizontal lifts as $\widetilde X=(X_0,a_X\partial_\vartheta)$, where $X_0=X-\frac{g_E(X,V)}{\ep^2+|V|^2_{g_E}}V$ and $a_X=-\frac{g_E(X,V)}{\ep^2+|V|^2_{g_E}}=-\frac{g_{E}(X_0,V)}{\ep^2}$, so that $g_{i,\ep}(X,X)=g_\ep(\widetilde{X},\widetilde{X})=|X_0|^2_{g_E}+\ep^2a_X^2$; similarly for $\widetilde{Y}$. By definition, $\widetilde X,\widetilde Y$ are both perpendicular to $\widehat{V}=(V,\partial_\vartheta)$ in $(D_i\times S^1,g_\ep)$; moreover, $\nabla^{g_E}_{X_0}V(z_i)=\left.\frac{\d}{\d t}\right|_{t=0}J_i(z_i+tX_0)=J_iX_0$ and $\nabla^{\ep^2\d\vartheta^2}_{\partial_\vartheta}\partial_\vartheta=0$, and therefore
    \[\nabla^{g_\ep}_{\widetilde{X}}\widehat{V}=(J_iX_0,0).\]

    For a tangent vector $\widetilde{W}$ in $(D_i\times S^1,g_\ep)$, write $\widetilde{W}^{\mathcal{V}}=\frac{g_\ep(\widetilde{W},\widehat{V})}{g_\ep(\widehat{V},\widehat{V})}\widehat{V}$. Since $(D_i\times S^1,g_\ep)$ is flat, by O'Neill's formula we have
    \[
        \begin{aligned}
            \sec_{g_{i,\ep}}(X,Y)&=\frac{3}{4}|[\widetilde{X},\widetilde{Y}]^{\mathcal{V}}|^2_{g_\ep}\\
            &=\frac{3}{4(\ep^2+|V|^2_{g_E})}g_\ep([\widetilde{X},\widetilde{Y}],\widehat{V})^2\\
            &=\frac{3}{4(\ep^2+|V|^2_{g_E})}[-g_\ep(\widetilde{Y},\nabla^{g_\ep}_{\widetilde{X}}\widehat{V})+g_\ep(\widetilde{X},\nabla^{g_\ep}_{\widetilde{Y}}\widehat{V})]^2\\
            &=\frac{3}{4(\ep^2+|V|^2_{g_E})}[-g_E(Y_0,J_iX_0)+g_E(X_0,J_iY_0)]^2\\
            &=\frac{3}{\ep^2+|V|^2_{g_E}}g_E(J_iX_0,Y_0)^2.
        \end{aligned}
    \]
    The last line of the equality comes from the skew-symmetry of $J_i$.

    We extend $X$ to an orthonormal basis $\{b_1=X,b_2,b_3,b_4\}$ of $(D_i,g_{i,\ep})$. By the basic properties of horizontal lifts, we have
    \[
        \begin{aligned}
            \Ric_{g_{i,\ep}}(X,X)
            &=\frac{3}{\ep^2+|V|^2_{g_E}}\sum_{k=1}^4g_E(J_iX_0,(b_k)_0)^2\\
            &=\frac{3}{\ep^2+|V|^2_{g_E}} |J_iX_0|_{g_{i,\ep}}^2\\
            &=\frac{3}{\ep^2+|V|^2_{g_E}}\min\limits_{s\in \R}|(J_iX_0,0)-s\widehat{V}|^2_{g_\ep}\\
            &=\frac{3}{\ep^2+|V|^2_{g_E}}\min\limits_{s\in\R}[|J_iX_0-sV|^2_{g_E}+\ep^2s^2].
        \end{aligned}
    \]
    Then, using $V=J_iz_i$ and the fact that $|J_iU|^2_{g_E}\geq\lambda^2_i|U|^2_{g_E}$ holds for any $U\in \C^2$, we get
    \[
        \begin{aligned}
            \Ric_{g_{i,\ep}}(X,X)&=\frac{3}{\ep^2+|V|^2_{g_E}}\min\limits_{s\in\R}[|J_i(X_0-sz_i)|^2_{g_E}+\ep^2s^2]\\
            &\geq\frac{3}{\ep^2+|V|^2_{g_E}}\min\limits_{s\in\R}[\lambda^2_i|X_0-sz_i|^2_{g_E}+\ep^2s^2]\\
            &=\frac{3\lambda_i^2}{\ep^2+|V|^2_{g_E}}\left(|X_0|^2_{g_E}-\frac{\lambda_i^2g_E(X_0,z_i)^2}{\ep^2+\lambda_i^2r_i^2}\right).
        \end{aligned}
    \]
    Here the last equality is simply obtained by minimizing a quadratic function. We now work in the orthonormal basis $\{e_1,e_2,e_3,e_4\}$. A direct computation gives $(e_l)_0=e_l$ for $l=1,2,3$, and $(e_4)_0=\frac{\ep^2}{\ep^2+|V|^2_{g_E}}e_4$; using furthermore $z_i=r_ie_1$ and $|V|^2_{g_E}=|J_iz_i|^2_{g_E}\geq\lambda_i^2|z_i|^2_{g_E}=\lambda_i^2r_i^2$, we obtain the estimate of $\Ric_{g_{i,\ep}}$ in this basis:
    \[
        \begin{aligned}
            \Ric_{g_{i,\ep}}
            &\geq\frac{3\lambda_i^2}{\ep^2+|V|_{g_E}^2}
            \diag{\frac{\ep^2}{\ep^2+\lambda_i^2r_i^2},1,1,\frac{\ep^2}{\ep^2+|V|_{g_E}^2}}\\
            &\geq\frac{3\lambda_i^2}{(\ep^2+|V|_{g_E}^2)^2}
            \diag{\ep^2,\ep^2+|V|_{g_E}^2,\ep^2+|V|_{g_E}^2,\ep^2}.
        \end{aligned}
    \]
\end{proof}

\begin{lemma}
    The second fundamental form of the boundary $\partial D_i$ in $(D_i,g_{i,\ep})$ satisfies
    \[\II_{g_{i,\ep}}\geq \frac{1}{r}\pi_K^*h_{i,0}(r).\]
    \label{IIiep}
\end{lemma}

\begin{proof}
    Let $\nu=z_i/r$ denote the unit outward normal vector on the boundary $\partial D_i$ in $(D_i,g_{i,\ep})$; it is easy to verify that its horizontal lift to $(D_i\times S^1,g_\ep)$ is $\widetilde{\nu}=(\nu,0)$. Now, for tangent vectors $X,Y$ of $\partial D_i$, we still write their horizontal lifts as $\widetilde{X}=(X_0,a_X\partial_\vartheta)$ and $\widetilde{Y}=(Y_0,a_Y\partial_\vartheta)$. Since $X$ and $V$ are both tangent to $\partial D_i$, so is $X_0$. Hence $\nabla^{g_E}_{X_0}\nu=X_0(z_i/r)=X_0/r$, and therefore we have
    \[
        \begin{aligned}
            \II_{g_{i,\ep}}(X,Y)\circ\pi_i&=\II_{g_\ep}(\widetilde{X},\widetilde{Y})\\
            &=g_\ep((\nabla^{g_E}_{X_0}\nu,0),(Y_0,a_Y\partial_\vartheta))\\
            &=\frac{1}{r}g_E(X_0,Y_0).
        \end{aligned}
    \]
    Since $e_1|_{\partial D_i}=\nu$, from the above discussion we obtain that the matrix of $\II_{g_{i,\ep}}$ with respect to $\{e_2,e_3,e_4\}$ is
    \[
        \II_{g_{i,\ep}}=
        \diag{\frac{1}{r},\frac{1}{r},\frac{\ep^2}{r(\ep^2+|V|^2_{g_E})}}
        \geq\diag{\frac{1}{r},\frac{1}{r},0}
        =\frac{1}{r}\pi_K^*h_{i,0}(r).
    \]
\end{proof}

The above lemma also tells us that, if we directly took $g_{i,\ep}$ as the final metric on $D_i$, the estimates obtained so far would not guarantee the positive definiteness of the sum of the two second fundamental forms along the gluing hypersurface. For this reason, a natural idea is to consider a conformal change of $g_{i,\ep}$. In what follows we write $r_i=|z_i|_{g_E}=\sqrt{|z_{i,1}|^2+|z_{i,2}|^2}$, let the conformal factor be $u(r_i)=u_{i,\ep}(r_i)$, and define $g_{D_i}$ by
\[g_{D_i}\coloneqq \e^{2u}g_{i,\ep}.\]
The basic formulas for conformal changes tell us that
\[
    \begin{gathered}
        \Ric_{g_{D_i}}=\Ric_{g_{i,\ep}}-2\Hess_{g_{i,\ep}}u+2\,(\d u)^2-\left(\Delta_{g_{i,\ep}}u+2|\d u|_{g_{i,\ep}}^2\right)g_{i,\ep},\\
        \II_{g_{D_i}}=\e^{u}[\II_{g_{i,\ep}}+\nu(u)g_{i,\ep}|_{\partial D_i}].
    \end{gathered}
\]
The second formula suggests using a conformal change to improve the lower bound for the second fundamental form: as long as we let $u|_{\partial D_i}=0$ to guarantee $g_{D_i}|_{\partial D_i}=g_{i,\ep}|_{\partial D_i}$, and $\nu(u)\gtrsim\ep$, we will be able to carry out the final gluing. Of course, we also need to design $u$ carefully to guarantee that $D_i$ still has positive Ricci curvature after the conformal change.

\begin{proposition}
    On $D_i=\{(z_{i,1},z_{i,2})\,|\,|z_{i,1}|^2+|z_{i,2}|^2\leq r^2\}$ define the function
    \[
        u(r_i)=u_{i,\ep}(r_i)=c\ep\left(\frac{1}{\sqrt{\ep^2+r^2}}-\frac{1}{\sqrt{\ep^2+r_i^2}}\right),
    \]
    where $c>0$ is a constant independent of $\ep$ and $i$. Write $g_{D_i}=\e^{2u}g_{i,\ep}$; then, when $c$ is sufficiently small, $g_{D_i}$ is a $T^2$-invariant metric of positive Ricci curvature on $D_i$. Moreover, on the boundary we also have $g_{D_i}|_{\partial D_i}=g_{i,\ep}|_{\partial D_i}$, and there exists a constant $C_D>0$ independent of $\ep$ such that the second fundamental form of the boundary satisfies
    \[\II_{g_{D_i}}\geq\frac{1}{r}\pi_K^*h_{i,0}(r)+ C_D\ep g_{i,\ep}|_{\partial D_i}.\]
    \label{final2}
\end{proposition}

\begin{proof}
    Clearly $u|_{\partial D_i}=0$, so the boundary condition is satisfied. Moreover, by Lemma \ref{conner}, the action of $T^2$ on $D_i$ does not change the modulus of $z_i$, so $u$ is a $T^2$-invariant function; combined with Lemma \ref{11}, this shows that $g_{D_i}$ is $T^2$-invariant. Next we look at the second fundamental form: since $\left.\nu(u)\right|_{\partial D_i}=u'(r)=\frac{c\ep r}{(\ep^2+r^2)^{3/2}}\gtrsim\ep$, combining this with Lemma \ref{IIiep} and the conformal transformation formula for the second fundamental form completes the estimate of $\II_{g_{D_i}}$.

    We now turn to the Ricci curvature. We only consider the case $r_i>0$; the estimate at $r_i=0$ follows directly by a continuity argument. Note that $\nabla^{g_{i,\ep}}r_i=e_1$, and therefore
    \[
        \begin{aligned}
            \Hess r_i(e_1,e_k)&=g_{i,\ep}(\nabla_{e_k}e_1,e_1)\\
            &=\frac{1}{2}e_kg_{i,\ep}(e_1,e_1)\\
            &=0\qquad (k=1,2,3,4),
        \end{aligned}
    \]
    \[
        \Hess r_i(e_a,e_b)=g_{i,\ep}(\nabla_{e_a}e_1,e_b)=\II_{g_{i,\ep}}(e_a,e_b)\qquad (a,b=2,3,4).
    \]
    Then, using the chain rule $\Hess u=u''(\d r_i)^2+u'\Hess {r_i}$ together with the two simple observations $|V|^2_{g_E}\geq r_i^2$ and $\ep\leq\sqrt{\ep^2+r_i^2}$, we obtain the following upper bound estimate for $\Hess_{g_{i,\ep}}u$ in this basis:
    \[
        \begin{aligned}
            \Hess_{g_{i,\ep}}u
            &=\diag{u'',\frac{u'}{r_i},\frac{u'}{r_i},\frac{\ep^2u'}{r_i(\ep^2+|V|^2_{g_E})}}\\
            &\leq c\diag{\frac{\ep^2}{(\ep^2+r_i^2)^2},\frac{1}{\ep^2+r_i^2},\frac{1}{\ep^2+r_i^2},\frac{\ep^2}{(\ep^2+r_i^2)^2}}.
        \end{aligned}
    \]
    Using the above two simple observations repeatedly, we can also obtain estimates for the remaining two terms in the conformal transformation formula for the Ricci curvature:
    \[
        \Delta_{g_{i,\ep}}u=u''+\frac{2u'}{r_i}+\frac{\ep^2u'}{r_i(\ep^2+|V|^2_{g_E})}\leq\frac{4c\ep^2}{(\ep^2+r_i^2)^2},
    \]
    and
    \[
        |\d u|^2_{g_{i,\ep}}=(u')^2=\frac{c^2\ep^2 r_i^2}{(\ep^2+r_i^2)^3}\leq\frac{c^2\ep^2}{(\ep^2+r_i^2)^2}.
    \]

    Now, combining the conformal transformation formula for the Ricci curvature with Lemma \ref{Riciep}, we obtain $\Ric_{g_{D_i}}\geq\diag{A,B,B,A}$, where $A=\frac{3\lambda_i^2\ep^2}{(\ep^2+|V|_{g_E}^2)^2}-\frac{(6c+2c^2)\ep^2}{(\ep^2+r_i^2)^2}$ and $B=\frac{3\lambda_i^2}{\ep^2+|V|_{g_E}^2}-\frac{(6c+2c^2)\ep^2+2cr_i^2}{(\ep^2+r_i^2)^2}$. Clearly, we can choose $c$ sufficiently small and independent of $\ep$ (for example, take $c\leq \lambda_i^2/(4\max\{a_i^4,b_i^4\})$) so that $\Ric_{g_{D_i}}>0$. Finally, since there are only finitely many $D_i$, we can also make the choice of $c$ independent of $i$.
\end{proof}

\begin{proof}[Proof of the Theorem]
    The metrics $g_{\mathrm{ext}}$ and $g_{D_i}$ are already $T^2$-invariant metrics of positive Ricci curvature on $M\setminus\interior D$ and $D_i$, respectively. Combining this with the estimates in Proposition \ref{final1} and Proposition \ref{final2}, we can take $\ep$ sufficiently small so that $C_D\ep>C_{\mathrm{ext}}\ep^{3/2}$, and then $\II_{\mathrm{ext}}+\II_{g_{D_i}}>0$. Hence, by an argument entirely analogous to that in Proposition \ref{quotient}, we can glue $g_{\mathrm{ext}}$ and $g_{D_i}$ together equivariantly (see \cite[Thm.~2]{BotvinnikWalshWraith2019}, \cite[Thm.~9.4]{Kankaanrinta2007}), in such a way that this gluing preserves positive Ricci curvature. This completes the proof of the theorem.
\end{proof}

\begin{remark}
    As observed by Grove and Ziller \cite[Example~4.4]{GroveZiller2012}, every $T^2$-action considered in this paper can be made polar. With suitable choices of the angular coordinates and the auxiliary metric $g_0$, the prescribed $T^2$-action is not only isometric but also polar with respect to the metric of positive Ricci curvature constructed above.
\end{remark}

\newpage

\begingroup
\renewcommand*{\bibfont}{\small}
\setlength{\bibitemsep}{3pt}
\setlength{\emergencystretch}{3em}
\printbibliography[title={References}]
\endgroup

School of Mathematical Sciences, Laboratory of Mathematics and Complex Systems, Beijing Normal University, Beijing 100875, P. R. China

Email address: \textbf{jm\_hu@mail.bnu.edu.cn}

\end{document}